\documentclass{article}
\usepackage{graphicx} 
\usepackage[latin9]{inputenc}
\usepackage{geometry}
\usepackage{amstext}
\usepackage{amsthm}
\usepackage{amssymb}
\usepackage{amsmath}
\usepackage{authblk}
\makeatletter
\numberwithin{equation}{section}

\usepackage{amscd}
\usepackage{amsfonts}
\usepackage{mathrsfs}
\usepackage{euscript}
\usepackage{xcolor}
\usepackage[
  backend=biber,
  style=alphabetic,
  doi=false,
  url=false,
  isbn=false,
  maxbibnames=999,
  minbibnames=999,
]{biblatex}
\renewbibmacro{in:}{}
\AtEveryBibitem{%
  \clearfield{pages}%
}
\DeclareFieldFormat[article]{title}{\mkbibemph{#1}}
\DeclareFieldFormat[article]{volume}{\mkbibbold{#1}}
\DeclareFieldFormat{journaltitle}{#1}

\newcommand{\Ric}{\mathrm{Ric}}
\newcommand{\Hess}{\mathrm{Hess}}

\usepackage{scalerel,stackengine}
\usepackage{amsmath}
\stackMath
\newcommand\widecheck[1]{%
\savestack{\tmpbox}{\stretchto{%
  \scaleto{%
    \scalerel*[\widthof{\ensuremath{#1}}]{\kern-.6pt\bigwedge\kern-.6pt}%
    {\rule[-\textheight/2]{1ex}{\textheight}}
  }{\textheight}%
}{0.5ex}}%
\stackon[1pt]{#1}{\scalebox{-1}{\tmpbox}}%
}
\usepackage{booktabs}
\usepackage{array}
\usepackage{enumerate}
\usepackage{lipsum}
\usepackage{biblatex}
\usepackage{verbatim}

\newcommand{\bR}{\mathbb{R}}

\theoremstyle{plain}
\newtheorem{theorem}{Theorem}[section]
\newtheorem{proposition}[theorem]{Proposition}
\newtheorem{lemma}[theorem]{Lemma}
\newtheorem{corollary}[theorem]{Corollary}

\theoremstyle{definition}

\newtheorem{example}[theorem]{Example}

\theoremstyle{remark}
\newtheorem{remark}[theorem]{Remark}

\global\long\def\Ric{\mathrm{Ric}}
\global\long\def\Hess{\mathrm{\mathrm{Hess}}}

\global\long\def\bbR{\mathbb{\mathbb{R}}}

\global\long\def\ad{\mathrm{ad}}
\global\long\def\tr{\mathrm{tr}}

\global\long\def\ker{\mathrm{ker}}

\newcommand{\fs}{\mathfrak{s}}
\newcommand{\fh}{\mathfrak{h}}
\newcommand{\fg}{\mathfrak{g}}

\newcommand{\fr}{\mathfrak{r}}

\title{Quasi Einstein metrics with constant scalar curvature in low dimensions}

\author{Eric Cochran, Nazia Valiyakath, William Wylie}
\date{}

\begin{document}

\maketitle

\begin{abstract}
    We classify non-Einstein $4$-dimensional compact $m$-quasi Einstein metrics with constant scalar curvature.  They are locally homogeneous quotients of either product geometries or the solvable Lie group $Sol_1^4$. The classification is new even in the locally homogeneous and near horizon geometry ($m=2$) cases. A consequence is that all non-Einstein $4$-dimensional compact $m$-quasi Einstein metrics with constant scalar curvature are locally homogeneous.  In $3$-dimensions this was previously proven by the first author.  The result is optimal in the sense that it is no longer true in dimension 5, as $\eta$-Einstein Sasakian metrics give examples that are constant scalar curvature but not locally homogeneous.  In dimension 5 we show that any left-invariant  $m$-quasi Einstein metric on a non-solvable simply connected unimodular Lie group is isometric to a product metric on  $SU(2) \times \bbR^2$.  When combined with work of the second author and Araujo, this gives a classification of all $5$-dimensional left-invariant $m$-quasi Einstein metrics on simply connected unimodular Lie groups. We also construct homogeneous non-Einstein,  non-Sasakian, $m$-quasi Einstein metrics on  $S^2\times S^3$. 
\end{abstract}

\section{Introduction}

An $m$-quasi Einstein metric is a Riemannian manifold $(M,g)$ with a vector field $X$ such that 
\begin{equation}
  \Ric + \frac{1}{2} L_X g - \frac{X^* \otimes X^*}{m} = \lambda g  \label{eq QE}
\end{equation} 
for some constants $m \neq 0$ and $\lambda$ where $L_X$ denotes the Lie derivative.

An $m$-quasi-Einstein manifold is a generalization of an Einstein manifold (the $X=0$ case). The name quasi-Einstein was introduced by Case, Shu and Wei in \cite{CSW} where the equation was studied in the case where $X$ is a gradient field, $X = \nabla f$.  The equation then becomes
\[ \Ric + \mathrm{Hess} f - \frac{df\otimes df} m = \lambda g.  \] Motivation for studying the gradient case came from its similarity to the gradient Ricci soliton equation $\Ric + \mathrm{Hess} f = \lambda g$, which describes the self-similar solutions to the Ricci flow.  In fact, the left hand side of the quasi-Einstein equation is called the Bakry-Emery Ricci tensor, and spaces with lower bounds on that tensor are examples of spaces that satisfy curvature-dimension inequalities. Moreover, gradient quasi-Einstein manifolds with $m>0$ a positive constant also describe warped product Einstein metrics \cite{KimKim}.  

The quasi-Einstein equation in the non-gradient setting has also been studied in general relativity.  That is, when $ m = 2$, the near horizon geometry of a stationary,  extremal black hole spacetime of dimension $n+2$ in vacuum with cosmological constant $\lambda$ exactly satisfies (\ref{eq QE}). There are many examples and classification results in the context  of near horizon geometries, see the survey \cite{KLSurvey}.   In the near horizon geometry context, if $X$ is (locally) the gradient of a function, then the spacetime is static, but there are many important non-static examples.  For example, the near horizon geometry of an extremal  Kerr spacetime, which describes a gravitational system of an isolated rotating black hole (possibly with cosmological constant) is a rotationally symmetric non-constant curvature non-gradient $2$-quasi Einstein metric on the $2$-sphere. Versions of the quasi-Einstein equation also appear in the literature as conformal Einstein metrics, Einstein-Weyl structures, and in projective geometry.  In some of these applications it is natural to allow $\lambda$ to be a function, but we will not do so in this paper. 

To our knowledge, the connection between the study of quasi-Einstein manifolds in Riemannian geometry and the study of near horizon geometries in general relativity was first explicitly pointed out by Khuri and Woolgar in \cite{KW1, KW2}.  Since then, there have been a number of works synthesizing the study of quasi-Einstein metrics and near horizon geometries.  See, for example, \cite{CD,CDKL,BGKW1,BGKW2,GKW,KWW, Wylie23}. This paper is in the same spirit. 

One of the results in \cite{CSW} is that a gradient compact quasi-Einstein manifold with constant scalar curvature must be Einstein.  A consequence is that there are no compact gradient locally homogeneous quasi-Einstein metrics that are not Einstein.  This result is not true in the non-gradient case, for example the locally homogeneous $3$-dimensional quasi-Einstein metrics are classified by Lim \cite{Lim} (in the near horizon case this classification also appeared earlier in \cite{KLSasakian, KLSurvey}). 

The first author showed in \cite{Cochran} that any compact $3$-dimensional $m$-quasi Einstein metric of constant scalar curvature is locally homogeneous.  We will generalize this result to four dimensions. Our starting point is the key structural result by Ghosh that for a compact quasi-Einstein metric with constant scalar curvature $X$ must be a Killing field with $|X|$ constant \cite[Theorem 4.2]{Ghosh}.  Compactness is necessary for this result,  as examples in \cite{HPW, PW} give $4$-dimensional gradient quasi-Einstein metrics on solvable Lie groups where $X$ is a left-invariant vector field but is not Killing.   We will give a classification of complete simply connected quasi-Einstein metrics with $X$ Killing field of constant length in dimension less than or equal to four. 

Suppose that $(M,g,X)$ is quasi-Einstein with $X \neq 0$ Killing and constant length. Let $K = \frac{X}{|X|}$ so that $K$ is a unit Killing field.  Then the quasi-Einstein equation becomes
\begin{eqnarray}
    \Ric(K, K) &=& \lambda + \frac{|X|^2}{m} \nonumber \\
    \Ric(K, E) &=& 0  \label{eqn:QEKill}\\
    \Ric(E, E) &=& \lambda \nonumber
\end{eqnarray}
where $E \perp K$, $|E|=1$. So being quasi-Einstein with $X$ a constant length Killing field is equivalent to  the Ricci tensor having two constant eigenvalues, with one eigenspace spanned by the Killing field $K$ and the other eigenspace the orthogonal complement of $K$. 

In dimension three, we show in the next section  that the proof in \cite{Cochran} extends from the compact case to the complete simply connected case with $X$  a constant length Killing field.  In dimension 4 we obtain the following new classification result. 

\begin{theorem} \label{Thm:4Dclassify}
    Let $(M^4, g, X)$ be a complete simply connected $m$-quasi Einstein metric with $X\neq 0$ a constant length Killing field. 
    \begin{enumerate}
        \item If $\lambda >0$ then $m<0$ and $(M,g)$ is isometric to $(\mathbb{R} \times S^3, ds^2 + g_{S^3})$, where $(S^3, g_{S^3})$ is a sphere of constant curvature and  $X = \pm\sqrt{-m\lambda} \frac{\partial}{\partial s}$.
        \item If $\lambda = 0$ then $m>0$ and $(M,g)$ is isometric to the Lie group $(\mathbb{R} \times SU(2), dr^2 + g_{SU(2)})$ where 
        \[  g_{SU(2)} = \frac{1}{b^2}\left( \frac{1}{2} (\sigma^1 \otimes \sigma^1 + \sigma^2 \otimes \sigma^2 ) + \sigma^3 \otimes \sigma^3 \right)  \]
        for some constant $b$ and $X=\pm (\sqrt{2m})b^2e_3$ where $\{\sigma^1, \sigma^2, \sigma^3\}$ is the basis of left-invariant one-forms dual to the basis  of left-invariant vector fields $\{e_1, e_2, e_3\}$ such that
        \[ [e_1 , e_2]= e_3 \qquad [e_2, e_3] = e_1 \qquad [e_3, e_1] = e_2. \]
        \item If $\lambda<0$ then $m>0$ and $(M,g)$ is either isometric to
        \begin{enumerate}
            \item $(\mathbb{R} \times H^3, ds^2 + g_{H})$ where $(H^3,g_H)$ is hyperbolic space and $X = \pm \sqrt{-m\lambda} \frac{\partial}{\partial s}$, or 
            \item  $(\mathbb{R}^4, h)$ where 
            \[ h = dr^2+ e^{-2c r} dx^2 + e^{2c r}dy^2 + (dz + 2cx dy)^2 \]   where $c=\sqrt{-\lambda/2 }$ and $X= \pm\sqrt{-2\lambda m}\frac{\partial}{\partial z}$.  
        \end{enumerate}
    \end{enumerate}
\end{theorem}

An immediate consequence of Theorem \ref{Thm:4Dclassify} is that all such manifolds are locally homogeneous.
\begin{corollary}
    Any complete non-Einstein $4$-dimensional quasi-Einstein metric with $X$ a constant length Killing field is locally homogeneous. 
\end{corollary}
This corollary follows from lifting to the universal cover,  since all of the metrics in Theorem \ref{Thm:4Dclassify} are homogeneous.  This is obvious from the construction in all cases except $(\mathbb{R}^4, h)$.   It turns out that this metric is also isometric to a left-invariant metric on the solvable Lie group $Sol_1^4$, see Remark \ref{rem:4Dmetric}. In fact, this example was also found by the second author in \cite{Val26}. 

On the other hand, the result of Ghosh shows that in the compact case constant scalar curvature implies $X$ is Killing. So we can apply Theorem \ref{Thm:4Dclassify} to the universal cover.   Recall that in 4-dimensional topology a geometry in the sense of Thurston is a pair $(X, G)$ where $X$ is a simply connected space and $G$ is a transitive group of isometries.  A manifold is said to be geometric and modeled on a geometry if it is a quotient  $X/\Gamma$ where $\Gamma$ is a discrete subgroup of $G$ acting freely.  Using this language, Theorem \ref{Thm:4Dclassify} implies the following 
\begin{theorem} \label{Thm:4Dcompact}
    If a compact $4$-manifold admits an $m$-quasi Einstein metric with constant scalar curvature and $X \neq 0$ then it is geometric.  If $\lambda \geq 0$ then it is  modeled on $\mathbb{R} \times S^3$.  If $\lambda<0$ then it is modeled on $\mathbb{R} \times H^3$ or $Sol_1^4. $
\end{theorem}

We also discuss which quotients of $\mathbb{R} \times S^3$ admit $m$-quasi Einstein metrics in Examples \ref{ex:lambda>0} and \ref{ex:lambda=0}. We note that the manifolds modeled on $Sol_1^4$ are classified in \cite{LT, Thuong}. For more topological information about manifolds modeled on these geometries see \cite{Hillman}.  

Since locally homogeneous Riemannian metrics always have constant scalar curvature, Theorem \ref{Thm:4Dcompact} also gives a classification of locally homogeneous compact quasi-Einstein metrics which is new. In fact, in the Einstein case Jensen classified  $4$-dimensional simply connected  homogeneous Einstein metrics \cite{Jensen}. The only examples are symmetric spaces.  When combined with our result,  this gives the following.

\begin{corollary}
    Let $(M^4, g,X)$ be a compact locally homogeneous  $m$-quasi Einstein metric. 
    \begin{enumerate}
        \item If $\lambda>0$ then either
        \begin{enumerate}
            \item $X=0$ and $(M,g)$ is a quotient of either $S^4, \mathbb{C}P^2$ or $S^2 \times S^2$, or
            \item $m<0$ and $(M,g)$ is a quotient of $\mathbb{R}\times S^3$.
        \end{enumerate}
        \item If $\lambda=0$ then either 
        \begin{enumerate}
            \item $X=0$ and $(M,g)$ is a flat manifold, or 
            \item $m>0$ and $(M,g)$ is a quotient of $\mathbb{R} \times SU(2)$.
        \end{enumerate}
        \item If $\lambda<0$ then either 
            \begin{enumerate}
            \item $X=0$ and $(M,g)$ is either a hyperbolic manifold, a quotient of complex hyperbolic space $\mathbb{C}H^2$ or $H^2 \times H^2$, or
            \item $m>0$ and $(M,g)$ is a quotient of $\mathbb{R}\times H^3$ or $Sol_1^4$.
        \end{enumerate}
    \end{enumerate}
\end{corollary}

In the $m=2$ case, this gives a new classification of the compact locally homogeneous vacuum near horizon geometries with cosmological constant in space-time dimension $D=6$.     

Classifying compact $m$-quasi Einstein metrics in low dimensions with less symmetry is much more difficult.  Even in dimension 2, the classification of compact quasi-Einstein metrics was only recently proven by Dunajski-Lucietti \cite{DL} when $m=2$ and by Colling-Dunajski \cite{CD} when  $m\notin(0,2)$.  In dimension 3, there are a number of examples, but a full classification is not known. For a classification result in the $m=2$ and  $\lambda=0$ case assuming $T^2$-symmetry see \cite[Theorem 4.5]{KLSurvey} and the references therein. 

In dimension higher than $4$ it is no  longer true that constant scalar curvature implies local homogeneity, even in the compact case.   Quasi-Einstein metrics with $X$ a constant length Killing field include as a sub-class Sasakian and $K$-contact $\eta$-Einstein metrics. The solution to a version of Calabi problem in Sasakian geometry gives many in-homogeneous examples of $5$-dimensional $\eta$-Einstein metrics, see \cite{BGM}. For similar examples in the near horizon literature see \cite{KLSasakian}.  A natural question in dimension $5$ and higher is to what extent we can construct examples that are not $K$-contact (note that the Sasakian and $K$-contact condition only make sense for odd-dimensional manifolds).  The second author has shown that the Heisenberg group, which is Sasakian, is the only nilpotent Lie group admitting a quasi-Einstein metric with $X$ Killing, but also constructs unimodular solvable examples, including  the metric $(\mathbb{R}^4, h)$,  that are not $K$-contact \cite{Val26}.  We also note that Chen, Liang and Zhu have proven that every compact simple Lie group except $SU(3), E_8,$ and $G_2$ admits non-trivial quasi-Einstein metrics with  most admitting infinitely many such metrics \cite{CLZ}. Note, however, that this does not shed much light on low dimensions since simple Lie groups do not exist between dimensions $4$ and $7$. 

In dimension $5$ we also study $m$-quasi Einstein metrics on Lie groups.  In recent work, the second author and Araujo have studied quasi-Einstein metrics on unimodular solvable Lie groups with $X$ left invariant (which implies $X$ is Killing in this case), obtaining a classification in dimension $5$.  We augment this result by showing the following:

\begin{theorem} \label{Thm:5DNonSolvable}
Let $(G,g)$ be a five dimensional simply connected unimodular non-solvable Lie group that is $m$-quasi Einstein with $X$ a Killing field.  Then $(G,g)$ is isometric to a product metric $(SU(2) \times \mathbb{R}^2, g_{SU(2)} + g_{flat})$ where $g_{SU(2)}$ is a metric defined as in Theorem \ref{Thm:4Dclassify}.
\end{theorem}

Combining this result  with the work in \cite{Val26} and \cite{Araujo-Valiyakath} gives the following classification:

\begin{theorem}\label{thm:5d-classification}
Let $(G,g,X)$ be an $m$-quasi-Einstein metric, where $(G,g)$ is a $5$-dimensional simply connected unimodular Lie group with left-invariant metric $g$, and $X\neq 0$ is a Killing vector field. Then $(G,g)$ is isometric to either the five-dimensional Heisenberg group with the nilsoliton metric, or to a product metric $(SU(2) \times \mathbb{R}^2, g_{SU(2)} + g_{flat}).$
\end{theorem}
In dimension five, there exists a non-nilpotent, solvable Lie group admitting an $m$-quasi-Einstein metric, but \cite{Araujo-Valiyakath} proves that the metric is isometric to Heisenberg.  We also note that left invariant $5$-dimensional Sasakian $\eta$-Einstein metrics on Lie groups  were also earlier classified in \cite{AFL}.

By Theorem \ref{Thm:4Dclassify}, a $4$-dimensional simply connected homogeneous quasi-Einstein metric with $X$ Killing is  isometric to a left-invariant metric on a Lie group.  The following result shows this is no longer true in dimension $5$. 

\begin{theorem} \label{thm:mqe_circ_bundle}
$S^2 \times S^3$ admits infinitely many non-homothetic homogeneous $m$-quasi Einstein metrics that are not Einstein. These examples can have  $\lambda>0$, $\lambda = 0$, or  $\lambda<0$ and infinitely many of them are non-Sasakian. 
\end{theorem}

\noindent Note that no Lie group can be diffeomorphic to $S^2 \times S^3$ since Cartan has shown that a Lie group has $\pi_2 =0$, but $\pi_2(S^2 \times S^3) = \mathbb{Z}$.


Our approach in proving the results of this paper is to focus on the unit Killing field $K$ and formulas for the curvature coming from the skew-symmetric endomorphism $\phi(\cdot) = \nabla_{\cdot} K$.  In the next section, we apply this approach to the 3-dimensional case and give a different, more direct,  proof of the classification of locally homogeneous unimodular $3$-dimensional quasi-Einstein metrics that argues solely from the existence of a left-invariant Killing field. As a result, we also show that a  left-invariant metric on $3$-dimensional Lie groups admits  a left-invariant Killing field if and only if it is $m$-quasi Einstein.  In the third section we consider the $4$-dimensional case, proving Theorems \ref{Thm:4Dclassify} and \ref{Thm:4Dcompact}.  In section 4, motivated by the $3$-dimensional result for Lie groups, we study the question of when a left-invariant metric on a $4$-dimensional Lie group admits a left-invariant Killing field and further when such a Killing field is an eigenvector for the Ricci tensor, obtaining a full classification (see Theorems \ref{Thm:LIKill} and \ref{Thm:4DLieEV}).  The results of section 4 can also be put together to give a different Lie group theoretic proof of Theorem \ref{Thm:4Dclassify} in the special case where the metric is assumed to be a left-invariant metric on a Lie group.   In section 5 we study quasi-Einstein metrics on $5$-dimensional Lie groups, proving Theorem \ref{Thm:5DNonSolvable}.  In section 6 we discuss the $5$-dimensional metrics that are constructed as circle bundles over $S^2 \times S^2$, proving Theorem \ref{thm:mqe_circ_bundle}. 

\section{The three dimensional case revisited}

The main result of this section is the classification of  $3$-dimensional quasi-Einstein metrics with $X$ a constant length Killing field.  As we discussed in the introduction, the proof is essentially the same as the proof in the compact case proven by the first author in \cite{Cochran}. It uses a result of Tanno in Sasakian geometry, so we will first discuss the relationship between our work and Sasakian and contact geometry. After proving the general result, we will also discuss in more detail the examples of left-invariant Killing fields and quasi-Einstein metrics on $3$-dimensional Lie groups.  

\subsection{Contact geometry, Sasakian geometry, and quasi-Einstein metrics}

Now we discuss the relationship between our work and Sasakian and Contact geometry. See the books  \cite{Blair, BG} for more complete background.   In Contact topology/geometry, one starts with a topological manifold with a contact structure and then layers more structure into the definitions as more geometry is introduced. Our perspective is different because we are taking the geometry, that is the metric $g$ and the unit Killing field $K$, as fixed.  This reduces the amount of choice in defining the structure. We start with a metric $g$ that admits a unit Killing field $K.$ Then it defines a $1$-form $\eta= g(K, \cdot)= K^*.$   

A $1$-form is called a \emph{contact form} if $\eta \wedge (d\eta)^n\neq 0$.   In our case, a simple calculation shows that $d\eta(X, Y) = 2g (\nabla_X K, Y)$. Then we have the endomorphism  $\phi(\cdot) = \nabla_{\cdot} K$, which is skew-symmetric with respect to $g$ since $K$ is Killing and satisfies $\phi(K)= \nabla_K K =0$ since $K$ is constant length. Thus, $\phi$ respects the canonical splitting of the tangent space given by $g$ and $K,$ $T_pM = \mathbb{R}K \oplus K ^{\perp}.$ 

To be more explicit, the skew-symmetry of $\phi$ implies that at each point, $\phi$ can be diagonalized over $\mathbb{C}$ with purely complex eigenvalues. This gives an orthonormal  basis of the tangent space at each point of the form  $\{K=V_0, V_1, \dots V_{l}, E_1, \dots,E_{2k}\} $ such that
\begin{equation} \label{eqn:eigenbasis}
    \nabla_K K = \nabla_{V_j} K = 0 \qquad \nabla_{E_{2i-1}}K = b_i E_{2i} \quad \nabla_{E_{2i}}K = -b_i E_{2i-1}  
\end{equation}
for some $b_i\neq 0$ where $j= 1, \dots, l$ and $i= 1, \dots, k$. From this normal form, it follows that 
\[ d\eta = 2\sum_{i=1}^k b_i \left(\sigma^{2i-1} \wedge \sigma^{2i}\right)\] where $\sigma^i$ is the dual one-form to $E_i$.  A simple calculation then shows that the form is contact if and only if  $\dim(\ker(\phi))=1$ or equivalently, if $l=0$ in the basis defined above. We can then see  that the existence of a contact form is only possible in odd dimensions. 

Given a contact form, a \emph{Reeb vector field} is a vector field $\xi$ such that $\eta(\xi)=1$ and $d\eta(\xi, X) = 0$ for all $X$.  Thus we can see from our set-up that $K$ is a Reeb vector field (and we will always take $K$ to be our Reeb vector field).  Then, given a contact structure and a metric,  the structure is called a \emph{contact metric structure} if $g(\phi(X), \phi(Y)) = g(X, Y) -\eta(X)\eta(Y)$.  A quadruple $(M, g, \eta, \phi)$ is called a \emph{ $K$-contact structure} if it is a contact metric structure and the Reeb vector field is Killing.  Thus, in our case where $g$ is fixed, $K$ is a unit Killing field,  $\eta(\cdot) = g(K, \cdot)$ and $\phi(\cdot) = \nabla_\cdot K$, since $\phi$ is skew-symmetric with respect to $g$,   $(M, g, \eta, \phi)$ defines a $K$-contact structure if and only if $\phi^2 = -id$ on $K^{\perp}$. Thus, the $K$-contact condition can be viewed as the odd dimensional version of a Hermitian structure, i.e. an almost complex structure and a metric that are compatible with each other. 

A \emph{Sasakian structure} is a $K$-contact structure that is \emph{normal}. It is the odd dimensional analogue of being K\"ahler.   Normal has many equivalent definitions, for our purposes we define a $K$-contact structure to be normal if  $(\nabla_U \phi)(V) = g(K,V)U- g(U,V)K  $. (See \cite[Theorem 6.3]{Blair}, note that it is common in the literature to define $\phi = - \nabla K$).

For the Riemannian geometer, perhaps the nicest interpretation of these different conditions comes from the curvature tensor that we collect in the next proposition. 

\begin{proposition} \label{prop:Contact}
Let $(M,g)$ be a Riemannian manifold and $K$ a unit Killing field. Let $\eta = g(K, \cdot)$ and $d\eta = 2g(\phi(\cdot), \cdot)$.  Then
\begin{enumerate}
    \item $\eta$ is a contact form if and only if $\sec(\pi)>0$ for all $2$-planes $\pi$ containing $K$. 
    \item $(M, g, \eta, \phi)$ defines a $K$-contact structure if and only if  $\sec(\pi)=1$ for all $2$-planes $\pi$ containing $K$.
    \item $(M, g, \eta, \phi)$ defines a Sasakian structure if and only if $R(U, K)V = g(K,V)U - g(U,V)K $.
\end{enumerate}

\end{proposition}

\begin{proof} 
To see this, consider the formula, (see for example, \cite[Proposition 8.1.3]{Petersen})
\begin{equation}
   (\nabla_U \phi)(V) = \nabla^2_{U,V} K = - R(K, U)V \label{eq KillingCurvature}
\end{equation}
which is valid for any Killing field. From (\ref{eq KillingCurvature}), using our definition of Sasakian, 3.) is immediate.  To see 1.) and 2.) let $U \perp K$ then 
\begin{equation} \label{eqn:KillSec}
R(U, K)K = - R(K, U)K = (\nabla_U \phi)(K) = - \phi(\nabla_U K) = -\phi^2(U). 
\end{equation}
So, 
\[  \sec(\pi) = R(U, K, K, U) = - g(\phi^2(U), U)= |\phi(U)|^2. 
\]
This shows that $\sec(\pi) \geq 0$ for all $\pi$ containing $K$. Note also that since $\phi$ is skew-symmetric, $\phi^2= \phi \circ \phi$ is symmetric and has  non-positive real eigenvalues. (In fact, from (\ref{eqn:eigenbasis})  $\{K, V_1, \dots, V_l, E_1, \dots,E_{2k}\}$ is also an eigenbasis for $\phi^2$ with eigenvalues $0, -b_i^2$.) 

From this, we  can see that the manifold is $K$-contact if and only if $\phi^2 = - id$ on $K^{\perp}$ if and only if $\sec(\pi)=1$ and that $\eta$ is a contact form if and only if $\sec(\pi)>0$. 
\end{proof}

Now we are ready to discuss the classification result in dimension $3$.

\begin{theorem} \label{Thm:3D-Noncompact}
Let $(M,g,X)$ be a complete simply connected $3$-dimensional $m$-quasi-Einstein metric with $X\neq 0$ a constant length Killing field.  Then $(M,g)$ is isometric to either a product metric on  $\mathbb{R} \times N$ where $N$ is a space of constant curvature, or it is isometric to a left-invariant metric on one of the Lie groups $SU(2)$, $\widetilde{SL}_2(\mathbb{R})$, or $H_3$ (the three dimensional Heisenberg group). 
\end{theorem}

\begin{proof}
    This result follows from the observation that the proof of Proposition 2.12 in \cite{Cochran} only uses compactness to show that $X$ is Killing and constant length, all of the other arguments are local in nature.  For completeness we review the main elements of the proof. 

    Let $K=\frac{X}{|X|}$ so that $K$ is a unit length Killing field, as above, define $\phi(\cdot) = \nabla_{\cdot} K$ so that $\phi$ is skew symmetric and $\phi(K)=0.$   
Consider an orthonormal basis for the tangent space, $\{K, U_1, U_2\}$.  Then from (\ref{eqn:KillSec})
\begin{eqnarray*}
    R(U_i, K, K, U_i) &=& |\phi(U_i)|^2
\end{eqnarray*} 
However, the quasi-Einstein condition, (\ref{eqn:QEKill}) implies that $\Ric(E_1, E_1) = \Ric(E_2, E_2)$, which in dimension $3$ is equivalent to $R(U_1, K, K, U_1) = R(U_2, K, K,U_2)$.  Then we have $\Ric(K,K) = 2R(U_i, K, K, U_i)$ so by (\ref{eqn:QEKill})
\[ R(U_i, K, K, U_i) = \frac{1}{2}\left(\lambda + \frac{|X|^2}{m}\right),\]
a non-negative constant.  If this constant is zero, then we have $\phi(U_1) = \phi(U_2) = 0$ and thus $K$ is a parallel field, yielding the case where $M$ is isometric to $\mathbb{R} \times N$.  

If $R(U_i, K, K, U_i)>0$, we can re-scale the metric such that $R(U_i, K,K, U_i) = 1$. Then \cite[Lemma 2.3]{Cochran} shows that the manifold is Sasakian.  Then by \cite[Proposition 4.1]{Tanno} $(M,g,X)$ is isometric to a left-invariant metric on $SU(2)$, $\widetilde{SL}_2(\mathbb{R})$, or $H_3$. 
\end{proof}

\subsection{Left-invariant Killing fields and quasi Einstein metrics }

In this sub-section we study left-invariant Killing fields and quasi-Einstein metrics in dimension $3$. In Proposition~\ref{Prop:3D Lie Algebra}, we classify the left-invariant metrics on \(3\)-dimensional Lie groups that admit a nonzero left-invariant Killing field. This result is known (see, for example, \cite{Perrone}). Then we will use this result to give a self-contained proof that every left-invariant metric on a $3$-dimensional Lie group that admits a left-invariant Killing field is $m$-quasi Einstein in Proposition \ref{Prop:3D mqe metrics}.  This generalizes to the non-unimodular case results of \cite{Lim} and also gives a more direct, self-contained, proof that does not appeal to Milnor's computations of curvature on $3$-dimensional unimodular Lie groups. We will also study similar questions in dimension $4$ in Section 4 of the paper.  Proposition \ref{Prop:3D mqe metrics} also lists explicitly all of the possible metrics and values of the parameters $\lambda$ and $m$ for the $3$-dimensional solutions. (As is pointed out in \cite{Cochran},  there was an error in the computation of $\lambda$ and $m$ in the $SL_2(\mathbb{R})$ case in \cite{Lim}.)

First we consider $3$-dimensional Lie groups that admit a left-invariant Killing fields. 

\begin{lemma} \label{Lemma:3D Lie group}
Let $(\Sigma^3, g)$ be a $3$-dimensional Lie group with a left-invariant metric that admits a left-invariant Killing field K of unit length. 
\begin{enumerate}
     \item If $\Sigma^3$ is unimodular, then 
    there are constants $b, p$ and an orthonormal basis  $\{K, U_1, U_2\}$ of left-invariant vector fields such that 
\[ [K, U_1] = pU_2 \qquad [K,U_2] = -p U_1 \qquad [U_1, U_2]= -2bK  \]
and 
\[ \nabla_{U_1} K = b U_2 \qquad \nabla_{U_2} K = -bU_1 \qquad \nabla_{U_1} U_2 = -bK. \]
\item If $\Sigma^3$ is  not unimodular, then 
there are constants $b, \alpha, \beta$ and an orthonormal basis  $\{K, U_1, U_2\}$ of left-invariant vector fields such that 
\[ [K, U_1] = [K,U_2] = 0 \qquad [U_1, U_2]= \alpha U_1 + \beta U_2 - 2bK  \]
and 
\begin{eqnarray*} \nabla_{U_1} K = b U_2 \qquad \nabla_{U_2} K = -bU_1 \qquad \nabla_{U_1} U_2 = \alpha U_1 -bK  \\  \nabla_{U_2} U_1 = -\beta U_2+bK\qquad \nabla_{U_1} U_1 = -\alpha U_2 \qquad \nabla_{U_2} U_2 = \beta U_1. 
\end{eqnarray*}
\end{enumerate}
\end{lemma}

\begin{proof}
      As above, we let $\phi(\cdot) = \nabla_{\cdot} K$. Since $K$ is left-invariant, so is $\phi$.  Since $K$ has constant length,  $K \in \ker(\phi)$.
    As in (\ref{eqn:eigenbasis}), $\phi$ can be diagonalized over $\mathbb{C}$ with purely complex eigenvalues.  Since $\phi$ is left-invariant, the eigenbasis can also be chosen to be left-invariant.  This gives us a basis of the Lie algebra, $\{K, U_1, U_2\}$ such that
    \[ \nabla_{U_1} K = bU_2 \qquad \nabla_{U_2} K= -b U_1.\]
    For the left-invariant vector fields $Y,Z$, we have 
\begin{eqnarray*} 0 &=& (L_K g)(Y,Z) = D_K(g(Y,Z)) - g([K, Y], Z) - g(Y, [K,Z]) \\
&=&  - g([K, Y], Z) - g(Y, [K,Z])
\end{eqnarray*}
So the map $\ad_K : Y \to [K,Y]$ is skew-symmetric.  In particular, this shows that  $g([K, U_i], U_i)=0$, $g([K, U_i], K) = 0$, and $g([K, U_1], U_2) = - g([K, U_2], U_1)$. This tells us that there is $p$ such that $[K, U_1] = pU_2$ and  $[K,U_2] = -p U_1$.   

By the Koszul formula, 
\begin{eqnarray*} 
2b = 2g(\phi(U_1),U_2)&=& 2 g(\nabla_{U_1} K, U_2) \\
&=& -g([K, U_1], U_2) - g([U_1,U_2],K) - g([K, U_2],U_1)  \\
 &=& -g([U_1,U_2],K).
\end{eqnarray*}
Then there are constants, $\alpha$ and $\beta$ such that  $[U_1, U_2] = \alpha U_1 + \beta U_2  -2bK.$  
 
If we assume the group is unimodular then   we have $ 0= \tr(\ad_{U_1}) = g([U_1, U_2], U_2) = \beta $ and $ 0= \tr(\ad_{U_2}) = g([U_2, U_1], U_1)=\alpha$. Then, we also have $g(\nabla_{U_i} U_j, U_k) =0$ for all $i,j,k \in \{1,2\}$ by Koszul formula, since $[U_i, U_j] \perp U_k$.  So we just have to compute 
 \begin{eqnarray*}
    2g(\nabla_{U_i} U_i, K) &=& g([U_i, U_i], K) - g([U_i, K], U_i) + g([K, U_i], U_i)  \\
     &=& 0 \\
     2g(\nabla_{U_1} U_2, K) &=& g([U_1, U_2], K) - g([U_2, K], U_1) + g([K, U_1], U_2) \\
     &=& -2b.
 \end{eqnarray*} 
 So $\nabla_{U_1} U_1 = \nabla_{U_2} U_2 = 0$ and $\nabla_{U_1} U_2 =-bK, $ this completes the proof of 1.).

If the group is not unimodular,  then $\alpha$ and $\beta$ are not both zero. In this case, the Jacobi identity tells us that
 \begin{eqnarray*}
     0 &=& [[U_1, U_2], K] + [[U_2, K], U_1] + [[K, U_1], U_2] \\
     &=& \alpha[U_1, K] + \beta[U_2, K] \\
     &=& -\alpha p U_2 + \beta p U_1, 
 \end{eqnarray*}
 which implies that $p=0$.  All of the computations in the unimodular case above hold  except for the vanishing of the terms $g(\nabla_{U_i} U_j, U_k)$.  In those cases we obtain the following non-zero terms from Koszul formula 
\begin{eqnarray*}
    2 g(\nabla_{U_1} U_1, U_2) &=& g([U_1, U_1], U_2) - g([U_1, U_2], U_1) + g([U_2, U_1], U_1) \\
    &=& -2\alpha \\
     2 g(\nabla_{U_2} U_2, U_1) &=& g([U_2, U_2], U_1) - g([U_2, U_1], U_2) + g([U_1, U_2], U_2) \\
    &=& 2 \beta \\
     2 g(\nabla_{U_1} U_2, U_1) &=& g([U_1, U_2], U_1) - g([U_2, U_1], U_1) + g([U_1, U_1], U_2) \\
    &=& 2\alpha.  
\end{eqnarray*}
Which gives 2.).
\end{proof}

We will find the ``normal form" given by the basis $\{K, U_1, U_2\}$ to be useful. We can also analyze the isomorphism type of Lie Algebras that arise based on the relative signs of the constants $b$ and $p$. This gives the following:

\begin{proposition} \label{Prop:3D Lie Algebra}
   Let $(\Sigma^3, g)$ be a $3$-dimensional Lie group with a left-invariant metric that admits a left-invariant Killing field K. Let $\mathfrak{g}$ be the Lie algebra of $\Sigma$, then either
   \begin{enumerate}
       \item $\mathfrak{g} \cong \mathbb{R}^3$, the Abelian Lie algebra,
       \item $\mathfrak{g} \cong \mathfrak{e}(2)$, the Lie algebra of rotations and translations of the plane,
       \item $\mathfrak{g} \cong \mathfrak{su}(2)$,
       \item $\mathfrak{g} \cong \mathfrak{sl}_2(\mathbb{R})$,
       \item $\mathfrak{g} \cong \mathfrak{h}^3$, the 3-dimensional Heisenberg Lie Algebra, or
        \item $\mathfrak{g} \cong \mathfrak{aff}(1) \oplus \mathbb{R}$, the product of the unique non-abelian $2$-dim Lie algebra and the real line. 
   \end{enumerate}
\end{proposition}

\begin{proof} 
We consider the basis as in the conclusion of Lemma \ref{Lemma:3D Lie group}.  First consider the unimodular case.  When $b=0, p=0$ we clearly get the Abelian Lie algebra,  $\mathbb{R}^3$.  If $b=0, p\neq 0$ then we have $\mathfrak{e}(2)$. Indeed, if we take $J = \frac{K}{p}$, then we have 
\[ [J, U_1] = U_2 \qquad [J, U_2] = -U_1 \qquad [U_1, U_2]=0 \]
so $J$ corresponds to the rotation in $\mathfrak{e}(2)$ and $U_1, U_2$ the translations. 

If $bp<0$, then the Lie algebra is $\mathfrak{su}(2)$.  To see this set 
\[ e_1 = \frac{1}{\sqrt{-2bp}} U_1 \qquad e_2 = \frac{1}{\sqrt{-2bp}} U_2  \qquad e_3 = \frac{1}{p} K. \]
Then direct calculation shows that 
\begin{eqnarray} [e_1, e_2] = e_3 \qquad  [e_2, e_3]=e_1 \qquad [e_3, e_1] = e_2  \label{eqn su(2)} \end{eqnarray}
giving the standard basis of $\mathfrak{su}(2)$. 

Similarly if $bp>0$, let
\[ \widetilde{e_1} = \frac{1}{\sqrt{2bp}} U_1 \qquad \widetilde{e_2} = \frac{1}{\sqrt{2bp}} U_2  \qquad \widetilde{e_3} = -\frac{1}{p} K. \]
Then we have 
\begin{eqnarray} [\widetilde{e_1}, \widetilde{e_2}] = \widetilde{e_3} \qquad  [\widetilde{e_2}, \widetilde{e_3}]=-\widetilde{e_1} \qquad [\widetilde{e_3}, \widetilde{e_1}] = -\widetilde{e_2}  \label{eqn sl(2)}\end{eqnarray}
giving a standard basis of $\mathfrak{sl}_2(\mathbb{R})$. 

If $p=0$, $b\neq 0$, we have a Lie algebra isomorphism to $\mathfrak{h}^3$  if we set 
\[ X = \frac{1}{2} U_1 \qquad Y = \frac{1}{2} U_2 \qquad Z = -\frac{b}{2} K \]
we have 
\begin{eqnarray} [X,Z] = [Y,Z] = 0 \qquad [X, Y] = Z.  \label{eqn h3} \end{eqnarray}

In the non-unimodular case,  we wish to show that the Lie algebra is isomorphic to $\mathfrak{aff}(1) \oplus \mathbb{R}$.  We have 
\[[U_1, K] = [U_2, K] = 0 \qquad  [U_1, U_2] = \alpha U_1 + \beta U_2 - 2bK\]
Let 
\[ f_1 = c U_1 + d U_2 \quad f_2 = \alpha U_1 + \beta U_2 - 2bK \quad f_3 = K \]
where 
\[ c =  \frac{\beta}{ \alpha^2 + \beta^2} \qquad d = \frac{-\alpha}{\alpha^2 + \beta^2} \]
so that $\alpha d - \beta c =-1. $ Then
\begin{eqnarray} \label{eqn aff}
    [f_1, f_2] = (\beta c - \alpha d)[U_1, U_2] = f_2 \qquad [f_1, f_3] = [f_2, f_3] = 0. 
\end{eqnarray}
Which gives the standard basis for $\mathfrak{aff}(1) \oplus \mathbb{R}$. 
 
\end{proof}

\begin{remark}
    For the rest of the paper we will use the equations (\ref{eqn su(2)}, \ref{eqn sl(2)}, \ref{eqn h3}, \ref{eqn aff}) to define the standard bases for the Lie algebras $\mathfrak{su}(2), \mathfrak{sl}_2(\mathbb{R}), \mathfrak{h}^3,$ and $\mathfrak{aff}(1) \oplus \mathbb{R}$ respectively. 
\end{remark}

We will next show that every $3$-dimensional Lie group that admits a left-invariant Killing field also admits an $m$-quasi Einstein metric.  For the purposes of the statement of the proposition, we will exclude cases of constant curvature metrics, which are the Lie groups corresponding to the first two Lie algebras of Proposition \ref{Prop:3D Lie Algebra} as well as the round metric on $SU(2)$.  While these are technically quasi-Einstein metrics, they are not ones where $K= \frac{X}{|X|}$. 

\begin{proposition} \label{Prop:3D mqe metrics}
    Let $(\Sigma^3,g)$ be a $3$-dimensional Lie group with a non-constant curvature left-invariant metric that admits a left-invariant Killing field K. Then, $(M, g, X)$ is $m$-quasi Einstein with $K = \frac{X}{|X|}$.  Moreover, if $g$ is not isometric to a product metric, then $\Ric(K, K)>0$.  In this case, if we re-scale the metric such that $\Ric(K,K) = 2$ then 
    \begin{enumerate}
        \item if $\mathfrak{g}=\mathfrak{su}(2)$, then, up to isometry, 
        \[ g = \frac{1}{-2p} \left(\sigma^1 \otimes \sigma^1 + \sigma^2 \otimes \sigma^2 \right)+ \frac{1}{p^2}(\sigma^3 \otimes\sigma^3) \]
        for some $p<0, p\neq -2$, and $\lambda=-2(1+p)$, where $\sigma^j$ are dual 1-forms to $e_j$.   In particular,
        \begin{enumerate}
            \item if $0>p>-1$ then $\lambda<0, m>0$,
            \item if $p=-1$ then $\lambda=0, m>0$,
            \item if $-1>p>-2$ then $\lambda>0, m>0$, and
            \item if $p<-2$ then $\lambda>0, m<0$.
        \end{enumerate}
        \item if $\mathfrak{g}=\mathfrak{sl}_2(\mathbb{R})$, then, up to isometry, 
        \[ g = \frac{1}{2p} \left(\widetilde{\sigma^1} \otimes \widetilde{\sigma^1} + \widetilde{\sigma^2} \otimes \widetilde{\sigma^2} \right)+ \frac{1}{p^2}(\widetilde{\sigma^3} \otimes \widetilde{\sigma^3}) \]
        for some $p>0$ and $\lambda=-2(1+p)<0$ and $m>0$ where $\widetilde{\sigma^j}$ are dual $1$-forms to $\widetilde{e_j}$.
        \item If $\mathfrak{g}=\mathfrak{h}^3$, then, up to isometry, 
        \[ g= \frac{1}{4} \left(\sigma^X \otimes \sigma^X +  \sigma^Y \otimes \sigma^Y+ \sigma^Z \otimes\sigma^Z \right)  \]
        $\lambda=-2$, $m>0$ where $\sigma^X, \sigma^Y, \sigma^Z$ are dual $1$-forms to $X,Y,Z$.
        \item If $\mathfrak{g}=\mathfrak{aff}(1 )\oplus \mathbb{R}$, then, up to isometry, g has matrix 
        \[ g= \left(\begin{array}{ccc} q^{-1} & 0 & 0 \\ 0 & q + 4 & -2\\ 0 & -2 & 1 \end{array}  \right)  \]
        for some $q>0$ where the matrix is in terms of the basis $\{ f_1, f_2, f_3\}$.   Moreover,  $\lambda = -2 - q <0$ and $m>0$. 
    \end{enumerate}
\end{proposition}

\begin{proof}
First, we compute the Ricci curvature in the basis $\{K, U_1, U_2\}$ given by Lemma \ref{Lemma:3D Lie group}.  We give a unified calculation that covers all of the possible values of the parameters $b, p, \alpha, \beta$.  We have $(\ref{eq KillingCurvature})$ which states
\[ (\nabla_U \phi)(V) = \nabla^2_{U,V} K = - R(K, U)V.\]
As in Proposition \ref{prop:Contact}, this gives $R(U, K)K = - \phi^2(U)$.
In particular,  $R(U_i, K, K) = b^2U_i$.  We also have 
\begin{eqnarray*}
    R(K, U_1, U_1) &=& -(\nabla_{U_1} \phi)(U_1)\\
    &=& -\nabla_{U_1} (\phi(U_1)) + \phi(\nabla_{U_1} U_1) \\
    &=& -b\nabla_{U_1} U_2 -\alpha \phi(U_2)\\
    &=& -b \alpha U_1 +b^2 K +\alpha bU_1 \\
    &=& b^2 K.
\end{eqnarray*}
Similarly, $R(K, U_2, U_2)=b^2 K$, so $\Ric(K) = 2b^2 K$.  
We also want to compute  
\[ \Ric(U_i)= R(U_i, K), K + R(U_i, U_j),U_j = b^2U_i + R(U_i,U_j)U_j. \]  We can compute the last term directly from the definition of the curvature tensor:
\begin{eqnarray*}
R(U_1, U_2)U_2 &=& \nabla_{U_1} \nabla_{U_2} U_2 - \nabla_{U_2} \nabla_{U_1} U_2 - \nabla_{[U_1, U_2]} U_2 \\
&=&  \nabla_{U_1} (\beta U_1) -\nabla_{U_2} (\alpha U_1 -bK) - \alpha\nabla_{U_1} U_2 - \beta \nabla_{U_2} U_2  +2b \nabla_{K} U_2\\
&=& -\alpha \beta U_2 - \alpha(-\beta U_2 + bK) -b^2 U_1 -\alpha(\alpha U_1 - bK)- \beta^2U_1  \\
&& + 2b\left( [K,U_2] + \nabla_{U_2} K\right)\\
&=& \left(- 3b^2 - 2bp - \alpha^2 - \beta^2 \right) U_1 \\
R(U_2, U_1)U_1 &=& \nabla_{U_2} \nabla_{U_1} U_1 - \nabla_{U_1} \nabla_{U_2} U_1 - \nabla_{[U_2, U_1]} U_1 \\
&=& \nabla_{U_2} (-\alpha U_2)  -\nabla_{U_1} (-\beta U_2 + bK) + \alpha \nabla_{U_1} U_1 + \beta \nabla_{U_2} U_1 -  2b \nabla_{K} U_1\\
&=& -\alpha \beta U_1 + \beta(\alpha U_1 - bK) - b^2 U_2 + \alpha(-\alpha U_1) + \beta(-\beta U_2 + bK) \\
&& - 2b\left( [K,U_1] + \nabla_{U_1} K\right)\\
&=& \left(-3b^2 - 2bp - \alpha^2 - \beta^2 \right) U_2 
\end{eqnarray*}
So we have
\[ \Ric(K) = 2b^2 K \quad \Ric(U_1) = -(2b^2+2bp+ \alpha^2 + \beta^2) U_1 \quad \Ric(U_2) = -(2b^2+ 2bp+\alpha^2 + \beta^2) U_2.   \]
This shows the metric is quasi-Einstein.   To analyze the metrics further, we now consider the unimodular and non-unimodular cases separately.  In the unimodular case ($\alpha=\beta = 0$) we have $\lambda =-2(b^2+bp).$  When $b=0$, the metric is flat, otherwise $\Ric(K,K)>0.$

 The $\Ric(K,K)=2$ normalization corresponds to $b=1$, so $\lambda = -2(1+p)$.  We also have $2 = \lambda + \frac{|X|^2}{m}$so  $m>0$ if $\lambda <2$ and $m<0$ when $\lambda >2$.  Thus $m>0$ when $p>-2$ and  $m<0$ when $p<-2$.  Note that the case $p=-2$ corresponds to the constant curvature metric on the sphere. 

 In the non-unimodular case, we have $p=0$, if we let $q = \alpha^2 + \beta^2$ we have $q>0$.  If $b=0$ we obtain a product metric of hyperbolic space with the real line.  Otherwise, $\Ric(K,K) >0$ and the normalization $b=1$ gives us that $\lambda = -2 - q$.  Since $\lambda <0$ and $\Ric(K,K)>0$ we have $m>0$. 

The form of the metrics in the standard basis then come from pushing forward the  metric with orthonormal basis $\{U_1, U_2, K\}$ using the isomorphisms described in the proof of Proposition \ref{Prop:3D Lie Algebra} to the standard bases of  $\mathfrak{su}(2)$ and $\mathfrak{sl}_2(\mathbb{R})$, $\mathfrak{h}_3$, and $\mathfrak{aff}(1) \oplus \mathbb{R}$ respectively.
 \end{proof}

 \begin{remark} \label{Remark: Heisenberg}
     The uniqueness of the metric up to isometry in the $\mathfrak{h}_3$ case is a bit misleading.  In fact, all left-invariant metrics on $\mathfrak{h}_3$ are isometric up to re-scaling and hence are quasi-Einstein.   This is caused by the large automorphism group of the Lie algebra.   In particular any matrix of the form 
     \[ A = \left[ \begin{array}{ccc} a_{11} & a_{12} & 0 \\ a_{21} & a_{22} & 0 \\ a_{31} & a_{32} & a_{11}a_{22} - a_{21}a_{12} \end{array} \right]  \]
     Gives an automorphism since $[AX, AY]=AZ$ and $AZ \in \mathfrak{z}(\mathfrak{h}_3)$. The $1/4$-factor in case 3 of Proposition \ref{Prop:3D mqe metrics} corresponds to normalizing so the $\Ric(K,K)=2$.    
 \end{remark}

 \begin{remark}
      In Sasakian geometry, the $\phi$-sectional curvature is the term $H = R(U, \phi(U),\phi(U), U)=R(U_1, U_2, U_2, U_1) = -3b^2 -2bp - \alpha^2 -\beta^2$.  As is well known in the Sasakian literature, $H$ distinguishes the isomorphism type of the Lie algebras.    That is, if $b$ is normalized to $1$ then   $H=-3$ in the $\mathfrak{h}^3$ case,  $H>-3$ in the $\mathfrak{su}(2)$ case and $H<-3$ in the $\mathfrak{sl}_2(\mathbb{R})$ and $\mathfrak{aff}(1) \oplus \mathbb{R}$ case. 
\end{remark}

\begin{remark}
 We note that at first glance, the appearance of the non-unimodular Lie group $\mathfrak{aff}(1)\oplus \mathbb{R}$ may seem to contradict Tanno's classification of Sasakian geometries with constant $\phi$ sectional curvature.  However, it turns out that the metric in this case is locally isometric to the left-invariant metrics on $SL_2(\mathbb{R})$, see \cite[Remark 3.1]{CP}. 
\end{remark}

\begin{remark}
    Applying Proposition \ref{Prop:3D mqe metrics} to the universal cover gives that any compact $3$-dimensional quasi-Einstein metric with constant scalar curvature is a quotient of one of the metrics by a discrete group of isometries acting freely. In order for the quotient to be quasi-Einstein, one also requires that group of isometries fix the Killing field $K$ so that it descends to a globally defined Killing field.   The topology of the compact quotients of these metrics are completely classified, see for example section 7 of \cite{BGM}. 
\end{remark}


\section{Classification of $4$-dimensional quasi-Einstein metrics with $X$ Killing}
In this section, we will consider the four-dimensional case.  First, in the next subsection we point out a ``short-cut" to the compact classification when $\lambda \geq 0$ which uses some fundamental results in geometry and topology along with the $3$-dimensional classification. We present the proof here as a warm up and for the edification of the reader, it is not necessary for our general proof. 

\subsection{Compact $4$-dimensional quasi-Einstein metrics with constant scalar curvature and $\lambda \geq 0$}

First we note  the following simple topological observation, which is a consequence of Poincare duality. 

\begin{proposition} \label{Prop:PD}
Any non-Einstein compact $4$-dimensional $m$-quasi Einstein metric with constant scalar curvature has infinite fundamental group. 
\end{proposition}
\begin{proof}
The existence of a nowhere vanishing vector field, $X$, implies that $\chi(M)=0$.  If the fundamental group were finite, then the universal cover with covering metric would be a compact quasi-Einstein metric with constant scalar curvature as well, and thus also has $\chi=0$.  But any simply connected compact $4$-manifold has $\chi(M) = 2 + b_2(M)>0$ by Poincare duality so this is a contradiction. 
\end{proof}
When the Ricci curvature is non-negative/positive we can combine Poincare duality with fundamental results of Myers and  Cheeger-Gromoll in Riemannian geometry to obtain the classification. 
\begin{proposition} 
Let $(M,g,X)$ be a compact $4$-dimensional $m$-quasi Einstein metric with constant scalar curvature and $\lambda \geq 0$ that is not Einstein. Then the universal cover of $M$  is diffeomorphic to $\mathbb{R} \times S^3$ and the covering metric is a product metric.  If $\lambda >0$, the metric on the $S^3$ factor is round.  If $\lambda = 0$ the metric on $S^3$ is the Berger sphere metric $g_{SU(2)}$ in Proposition \ref{Prop:3D mqe metrics}. 
\end{proposition}

\begin{proof}
   By the same argument as in the proof of Theorem \ref{Thm:3D-Noncompact} using (\ref{eq KillingCurvature})  we obtain that $\Ric(K, K) \geq0$ and is equal to zero if and only if $K$ is parallel.  Therefore, since $\Ric(K,K) = \lambda + \frac{|X|^2}{m}$ and  $|X|^2$ is constant, $\Ric(K,K)$ is a constant that is greater than or equal to $0$ and $\Ric(K,K)=0$ if and only if $K$ is parallel.  

    Now the argument breaks down along cases involving the signs of $\Ric(K,K)$ and $\lambda$.  First note that if both numbers are zero, then $X=0$ and the metric is Einstein. 
    
    If $\lambda >0$ and $\Ric(K,K)>0$, then $(M^4, g)$ has positive Ricci curvature and thus has finite fundamental group by Myers' theorem, which is not possible by Proposition \ref{Prop:PD}.
    
    If $\lambda =0$ and $\Ric(K,K) >0$  then $\Ric \geq 0$ and, by the Cheeger-Gromoll splitting theorem, since $\pi_1(M)$ is infinite, the universal cover must split isometrically as a product $(\mathbb{R} \times \widetilde{N}^3, d\theta^2 + g_{\widetilde{N}})$. If $\Ric(K,K)=0$ and $\lambda>0$, then $K$ must be tangent to the $\mathbb{R}$ factor and $\Ric_{g_{\widetilde{N}}}=\lambda g_{\widetilde{N}}$.  Then $(\widetilde{N},g_{\widetilde{N}})$ is the round $3$-sphere as it is a simply connected $3$-dimensional Einstein metric with positive Einstein constant.  
    
    If $\Ric(K,K)>0$ and $\lambda=0$ we also have $\Ric \geq 0$ and that the universal cover must split isometrically as a product $(\mathbb{R} \times \widetilde{N}^3, d\theta^2 + g_{\widetilde{N}})$.  But now, since $K$ is an eigenvector for the Ricci tensor with $\Ric(K,K)>0$, $K$ must be tangent to the $\widetilde{N}$ factor.  Then $(\widetilde{N}, g_{\widetilde{N}})$ must be a simply connected $3$-dimensional $m$-quasi Einstein metric with constant scalar curvature, $\lambda =0$, and $\Ric(K,K)>0$.  From the $3$-dimensional classification, it follows that $(\widetilde{N}, g_{\widetilde{N}})$ is, up to rescaling, the left-invariant metric on $SU(2)$ give in Proposition \ref{Prop:3D mqe metrics} case (1b). 
    \end{proof}


\subsection{Classification in the general case}
Now we turn our attention to the more general result.  We assume that $(M^4,g,X)$ is an $m$-quasi Einstein metric with $X$ a constant length Killing field.  We let $K = \frac{X}{|X|}. $ As in the three-dimensional case, we consider the skew-symmetric (1,1) tensor, $\phi(\cdot) = \nabla_{\cdot} K$ at each point.  As before,  $K \in \ker(\phi)$. Since the image of a skew-symmetric operator is even dimensional, this implies that  $\dim(\ker(\phi)) = 2$ or $4$ at each point.  If $\dim(\ker(\phi))= 4$ at every point, then $K$ is parallel and the metric will split. 

So, if $K$ is not parallel we must have that $\dim(\ker(\phi)) = 2$ somewhere on the manifold.   Then we can diagonalize $\phi$ over $\mathbb{C}$.  Since $\phi$ is skew-symmetric, the non-zero eigenvalue of $\phi$ is pure imaginary and, in a neighborhood of each point where $\dim(\ker(\phi)) = 2$, we obtain an orthonormal basis of $T_pM$, $\{K, V, E_1, E_2\}$ such that 
\[ \phi(K) = \phi(V) = 0 \qquad \phi(E_1) = b E_2 \qquad \phi(E_2) = -b E_1. \]

We will generalize this situation slightly for the next proposition in order to also apply it in the $5$-dimensional case later.  That is, we assume we have an $n$-dimensional manifold with a unit Killing field and that has $\dim(\ker(\phi))=n-2.$

\begin{proposition} \label{Prop:Killing Calc}
Let $M$ be a Riemannian $n$-manifold admitting a unit Killing field $K$ with $\phi(\cdot) = \nabla_{\cdot} K$ and $\dim(\ker(\phi))=n-2$.  Let $x\in M$ and let $\{K, V_1, \dots V_{n-3}, E_1, E_2\}$ be an orthonormal basis valid in neighborhood of $x$ that diagonalizes $\phi$ over $\mathbb{C}$ so that
\[ \nabla_K K = \nabla_{V_j} K =  0 \quad \nabla_{E_1} K = bE_2 \quad \nabla_{E_2} K = -bE_1\]
for some function $b\neq 0$. 
Then
\begin{enumerate}
    \item $[K,E_i], [K, V_i], [V_j, E_i], [V_i, V_j] \perp K \quad \& \quad  [E_1, E_2] = -2bK + U, \quad U \perp K$,
    \item $R(E_1, K)K = b^2 E_1, \qquad R(E_2, K)K=b^2 E_2, \qquad R(V_j,K)K = 0$, 
    \item $[K, V_j], [V_j, V_l] \perp E_1, E_2$, moreover, 
    \begin{enumerate}
        \item if $n=4$ then $[K, V_1]=0$ and
        \item if $n=5$ there is a function $c$ such that $[K, V_1]=cV_2$ and $[K, V_2]=-cV_1$,
    \end{enumerate}  
    \item  There is a function $p$ such that 
    \[ [K, E_1]=pE_2 \quad [K, E_2]=-pE_1, \text{and,} \] 
    \item $g([V_j, E_1], E_1) + g([V_j, E_2], E_2) = D_{V_j}(\log(|b|))$ for all $j$. 
\end{enumerate}
\end{proposition}
\begin{proof}
For $Y,Z$, vectors  such that  $g(Y,Z)$ is constant in a neighborhood of a point then 
\begin{eqnarray*} 0 &=& L_K g(Y,Z) = D_K(g(Y,Z)) - g([K, Y], Z) - g(Y, [K,Z]) \\
&=&  - g([K, Y], Z) - g(Y, [K,Z])
\end{eqnarray*}
So the map $Y \to [K,Y]$ is skew-symmetric on such vector fields and, by the Koszul formula, \begin{eqnarray*} 2 g(\nabla_Y K, Z) &=& -g([K, Y], Z) - g([Y,Z],K) - g([K, Z],Y)  \\
2g(\phi(Y),Z) &=& -g([Y,Z],K).
\end{eqnarray*}
Which implies the first statement that 
\[  [K,E_i],[K, V_i], [V, E_i], [V_i, V_j]\perp K \quad \& \quad  [E_1, E_2] = -2bK + U, \quad U \perp K.  \]
To compute the curvature, we again use (\ref{eq KillingCurvature}).  By \ref{eqn:KillSec}, $R(U, K)K= -\phi^2(U)$, which implies part 2.) as $\phi^2(E_1) = -b^2E_1, \phi^2(E_2) = -b^2 E_2,$ and $\phi^2(V_j) = 0$.  

Now to prove part 3.). Let $V, W \in \ker(\phi)$.  Consider the Bianchi identity
\begin{eqnarray*}
  0 =   R(K, V) W + R(V, W) K + R(W, K)V 
\end{eqnarray*}
Let $Y$ be any vector, then 
\begin{eqnarray*}
-g(R(V,W)K, Y) &=& -g(R(K, Y)V, W) \\
&=& g((\nabla_Y \phi)(V), W) \\
&=& g(\nabla_Y(\phi(V)), W)-g(\phi(\nabla_Y V), W) \\
&=&0. 
\end{eqnarray*}
Since $Y$ is arbitrary this gives us that $R(V,W)K=0$. 
We then have 
\begin{eqnarray*}
  0= R(K, V) W - R(K,W)V &=& -(\nabla_V \phi)(W) + (\nabla_W \phi)(V) \\
  &=& \phi(\nabla_V W) - \phi(\nabla_W V) \\
  &=& \phi([V, W]),
\end{eqnarray*}
so $[V,W] \in \ker(\phi)$.  Since $\ker(\phi)$ is orthogonal to $E_1, E_2$ this is equivalent to $[K, V_j], [V_j, V_l] \perp E_1, E_2$.  In dimension $4$, this implies that $[K, V]=0$  because  $[K,V]\perp \mathrm{span}\{K, E_1, E_2\}$ implies $[K,V]$ is parallel to $V$ but $g([K,V], V)=0$ by skew-symmetry of $[K, \cdot]. $ Similarly in dimension $5$, we have $g([K, V_i], V_i)=0$ so $[K, V_1]=cV_2$ and by skew-symmetry $[K, V_2]=-cV_1.$

To prove part 4.) we also use the skew-symmetry of $[K,\cdot]$ to obtain
\begin{eqnarray*}
    g([K, E_i], V_j) = - g([K,V_j], E_i) = 0,   \qquad g([K,E_i], E_i) = 0.
\end{eqnarray*}
So $[K, E_1]=pE_2$ and $[K, E_2]=-pE_1.$

The proof of part 5.) is similar to part 3.).  By the Bianchi identity we have
\begin{equation}  R(K, E_1, E_2, V_j) - R(K, E_2, E_1, V_j) = -R(E_1, E_2, K, V_j) \label{eqn Bianchi}
\end{equation}
Then we can compute each term
\begin{eqnarray*}
    R(K, E_1, E_2, V_j) &=& -g((\nabla_{E_1} \phi)(E_2), V_j) \\
    &=& -g(\nabla_{E_1}(\phi(E_2)), V_j) + g(\phi(\nabla_{E_1} E_2), V_j) \\
    &=& b g(\nabla_{E_1} E_1, V_j)\\
R(K, E_2, E_1, V_j) &=& -g((\nabla_{E_2} \phi)(E_1), V_j) \\
    &=& -g(\nabla_{E_2}(\phi(E_1)), V_j) + g(\phi(\nabla_{E_2} E_1), V_j) \\
    &=& -b g(\nabla_{E_2} E_2, V_j)\\
R(E_1, E_2, K, V_j) &=& R(K, V_j, E_1, E_2)\\
&=& -g((\nabla_{V_j} \phi)(E_1), E_2) \\
&=& -g(\nabla_{V_j} ( \phi(E_1)), E_2) + g(\phi(\nabla_{V_j}E_1), E_2) \\
&=& -g(\nabla_{V_j} ( bE_2), E_2) - g(\nabla_{V_j}E_1, \phi(E_2))\\
&=& -D_{V_j}b - bg(\nabla_{V_j} E_2, E_2) +bg(\nabla_{V_j} E_1, E_1) \\
&=& -D_{V_j} b
\end{eqnarray*}
By Koszul's formula we also have $g(\nabla_{E_i} E_i, V_j) = g([V_j, E_i], E_i). $ So plugging this back into (\ref{eqn Bianchi}) gives us 
\[ bg([V, E_1], E_1) + bg([V, E_2], E_2) = D_{V_j} b\]
Which implies 5.)
\end{proof}

\begin{remark} 
So far, we have only used that $K$ is a unit Killing field and we only know that coefficients in the structure constants in terms of the basis are functions on $M$.  However, from Proposition \ref{Prop:Killing Calc}~2) we can see that
\[ \Ric(K,K) = 2 b^2.\] So for the metric to be quasi-Einstein it is necessary that $b$ is constant. In particular, if we have a quasi-Einstein metric, we must have that $\dim(\ker(\phi))$ is constant on the (connected) manifold. 
\end{remark}

Returning to the $4$-dimensional case,  under the assumption that $b$ is constant, we prove the following characterization of when $K$ is an eigenvector of the Ricci tensor.

\begin{lemma} \label{Lem:EigenRic}
Let $M$ be a complete Riemannian $4$-manifold admitting a unit Killing field $K$ with $\phi(\cdot) = \nabla_{\cdot} K$ and $\dim(\ker(\phi))=2$ at all points.  Let $p\in M$ and let $\{K, V, E_1, E_2\}$ be an orthonormal basis valid in neighborhood of $T_pM$ that diagonalizes $\phi$ over $\mathbb{C}$ so that
\[ \nabla_K K = \nabla_V K =  0 \quad \nabla_{E_1} K = bE_2 \quad \nabla_{E_2} K = -bE_1,\]
where $b\neq 0$ is constant.  Then $K$ is an eigenvector for Ricci if and only if $d(V^*) = 0$. 
\end{lemma}

\begin{proof}
    Recall that $V^*(Y) = g(V,Y)$ and that $d(V^*)$ can be computed as the skew-symmetrized covariant derivatives $d(V^*)(U,W) = g(\nabla_U V, W) - g(\nabla_W V, U)$ so we have, for any $U$ that 
    \begin{eqnarray*}
        d(V^*)(V, U) &=& g(\nabla_V V, U) - g(\nabla_U V, V) \\
        &=& g(\nabla_V V, U)\\
        d(V^*)(K,U)&=& g(\nabla_K V, U) - g(\nabla_U V, K) \\
        &=& g(V, \nabla_U K) \\
        &=& g(V, \phi(U)) \\
        &=& -g(\phi(V), U)\\
        &=& 0
    \end{eqnarray*}
    Where we have used the facts that $|V|^2=1$, $g(K,V) =0$, and $\nabla_K V = [K, V] = 0.$ The only other term to compute is 
    \begin{eqnarray*}
        d(V^*)(E_1, E_2) &=& g(\nabla_{E_1} V, E_2) - g(\nabla_{E_2} V, E_1) \\
        &=& -g(V, \nabla_{E_1} E_2) + g(V, \nabla_{E_2} E_1) \\
        &=& -g(V, [E_1, E_2])
    \end{eqnarray*}
    Putting this together, we see that $d(V^*)=0$ if and only if $g(\nabla_V V, E_i)=0$ and $[E_1, E_2] \perp V$.  Note also that, by Koszul's formula, 
    \[ g(\nabla_V V, E_i) = g([E_i, V], V)\]
    So this condition is equivalent to $[V, E_i] \perp V$. 

    Now we consider the computation of $\Ric(K)$. We again use (\ref{eq KillingCurvature}) to compute the curvature terms containing $K$.  First we compute

\begin{eqnarray*}
    R(K, E_1) E_1 &=& -(\nabla_{E_1} \phi)(E_1) \\
    &=& -\nabla_{E_1}(\phi(E_1)) + \phi(\nabla_{E_1} E_1) \\
    &=& -b \nabla_{E_1} E_2 + \phi(\nabla_{E_1} E_1)\\
    R(K, E_2) E_2&=& -(\nabla_{E_2} \phi)(E_2) \\
    &=& -\nabla_{E_2}(\phi(E_2)) + \phi(\nabla_{E_2} E_2) \\
    &=& b \nabla_{E_2} E_1 + \phi(\nabla_{E_2} E_2)  \\
    R(K, V)V &=& -(\nabla_V \phi)(V)\\
    &=& -\nabla_V(\phi(V)) + \phi(\nabla_V V) \\
    &=& \phi(\nabla_{V} V)
\end{eqnarray*}
So that 
\begin{eqnarray*}
    \Ric(K) &=& R(K, E_1) E_1 + R(K, E_2) E_2 + R(K, V)V \\
    &=& -b [E_1, E_2] +  \phi\left( \nabla_{E_1} E_1 +  \nabla_{E_2}E_2 + \nabla_V V \right)
\end{eqnarray*} So the condition that $K$ is an eigenvector of the Ricci tensor gives us that 
\begin{eqnarray*}
    0 &=& \Ric(K, V)\\
    &=& -bg([E_1, E_2], V) + g(  \phi\left( \nabla_{E_1} E_1 +  \nabla_{E_2}E_2 + \nabla_V V\right), V)\\
    &=& -bg([E_1, E_2], V) - g( \nabla_{E_1} E_1 +  \nabla_{E_2}E_2 + \nabla_V V, \phi(V))\\
    &=& -bg([E_1, E_2], V),\\
    0&=& \Ric(K, E_1) \\
    &=& -bg([E_1, E_2], E_1) + g(  \phi\left( \nabla_{E_1} E_1 +  \nabla_{E_2}E_2 + \nabla_V V\right), E_1)\\
    &=& -bg([E_1, E_2], E_1) -g(   \nabla_{E_1} E_1 +  \nabla_{E_2}E_2 + \nabla_V V, \phi(E_1))\\
    &=& -bg(\nabla_{E_1} E_2, E_1) - bg(\nabla_{E_1} E_1, E_2) -bg( \nabla_V V, E_2) \\
    &=& -b\left( D_{E_1} g(E_1, E_2) \right) - bg( \nabla_V V, E_2)\\
    &=& -b g(\nabla_V V, E_2), \\
    0&=& \Ric(K, E_2) \\
    &=& -bg([E_1, E_2], E_2) + g(  \phi\left( \nabla_{E_1} E_1 +  \nabla_{E_2}E_2 + \nabla_V V\right), E_2)\\
    &=& -bg([E_1, E_2], E_2) -g(   \nabla_{E_1} E_1 +  \nabla_{E_2}E_2 + \nabla_V V, \phi(E_2))\\
    &=& bg(\nabla_{E_2} E_1, E_2) + bg(\nabla_{E_2} E_2, E_1) +bg( \nabla_V V, E_1) \\
    &=& b\left( D_{E_2} g(E_1, E_2) \right) + bg( \nabla_V V, E_1)\\
    &=& b g(\nabla_V V, E_1).
\end{eqnarray*}
Thus, since $b\neq 0$ we obtain that $K$ is an eigenvector of the Ricci tensor if and only if $[E_1, E_2] \perp V$ and $g(\nabla_V V, E_i) = 0$, which is the criteria for $d(V^*)=0$ that we derived above. 
\end{proof}

In order to obtain a global theorem, we will assume that our manifold is complete and simply connected.  We have the closed one form $V^*$ in a neighborhood around  each point in the manifold. If we make the additional assumption that the manifold is simply connected, we are able to obtain the following global structure.  Below we will be able to apply this global lemma to the universal cover of a complete quasi-Einstein manifold with $X$ Killing. 

\begin{lemma} \label{Lemma:Global}
    Suppose that $(M,g)$ is a complete, simply connected $4$-dimensional Riemannian manifold that admits a unit Killing vector field $K$ that is an eigenvector of the Ricci tensor with constant non-zero eigenvalue, then $(M, g)$ is isometric to $ (\mathbb{R} \times \Sigma^3, dr^2 + g_r)$, with $g_r$ a one-parameter family of metrics on a $3$-manifold, $\Sigma$. $K$ is tangent to $\Sigma$ at each point,  $K \in ker(II_r)$, and $\tr(II_r)=0$ where $II_r$ is the second fundamental form of the level sets $\{r\} \times \Sigma$.  In particular, the restriction of $K$ to $\{r\} \times \Sigma$ is a unit Killing field on $(\Sigma, g_r)$ for each $r$. 
\end{lemma}

\begin{proof}

We have the frame $\{K, V, E_1, E_2\}$ as in Proposition \ref{Prop:Killing Calc} around each point.  We first want to see that the vector field $V$ is defined globally.  To see this, first note that we are assuming that the Killing vector field, $K$, is defined on the entire manifold, and thus the skew-symmetric endomorphism $\phi$ is also defined on the entire manifold.  Moreover, the assumption that $K$ is an eigenvector of $\Ric$ with constant non-zero  eigenvalue implies that $b\neq 0$ must be constant.  Then $\ker(\phi)$ is a distribution on the manifold of rank $2$ and  $K$ is a globally defined non-vanishing smooth vector field in $\ker(\phi)$.   The orthogonal complement of $K$ in $\ker(\phi)$ then defines a line bundle over $M$.  Since every line bundle over a simply connected manifold is trivial, we can choose $V$ as a section of this bundle, giving a globally defined and smooth vector field in $\ker(\phi)$ that is perpendicular to $K$.  Moreover, since the manifold is simply connected, $d(V^*)=0$, implies there is a globally defined function on the universal cover, $r$ such that $V=\nabla r$ and $|\nabla r|^2 =1$ everywhere.  The flow of $\nabla r$ then gives the product splitting 
\[  M = \mathbb{R} \times \Sigma^3 \qquad g = dr^2 +g_r \]
Where $\{r_0\} \times \Sigma$ are the level sets $\{ x: r(x)=r_0\}$.  The second fundamental form of the level sets is given by $\Hess r$ and $\nabla r = V$ in our original eigenbasis of $\phi$, so we have from the construction that $K$ is tangent to $\{r\} \times \Sigma$ for each $r$.  Then, since the flow of $K$ is by isometries, of $g$, it must restrict to isometries of $g_r$. In fact, in our case, since $b\neq 0$ the fact that $\nabla_K V=0$ implies that $K$ is tangent to the level sets and is in the kernel of the second fundamental form of the level sets. Let $\nabla^r$ be the Levi-Civita connection of the level set, $\{r\} \times \Sigma$, then, since $K$ is in the kernel of $II_r$ we in fact  have that
\[ \nabla^r_U K = \nabla_U K + II_r(U,K)V=\nabla_U K. \]
The fact that $\tr(II_r)=0$ follows directly from Proposition \ref{Prop:Killing Calc}~5). since 
\[ g([V, E_i], E_i) = g(\nabla_V E_i, E_i) - g(\nabla_{E_i} V, E_i) = -II_r(E_i, E_i). \]

\end{proof}

We are now ready to prove our main theorem. 

\begin{theorem} \label{Thm: rigidity}
Let $(M,g,X)$ be a complete simply connected $4$-dimensional $m$-quasi Einstein metric such that $X\neq 0$ is a constant length Killing field. 
\begin{enumerate}
    \item If $\lambda + \frac{|X|^2}{m} = 0$, then $M = \mathbb{R} \times N$ with product metric $g=ds^2 + g_N$ where $K = \frac{\partial}{\partial s}$.
    \item If $\lambda + \frac{|X|^2}{m}\neq 0$ and $\lambda=0$, then $M = \mathbb{R} \times \Sigma$ with product metric $g=dr^2 + g_{\Sigma}$ where $V = \frac{\partial}{\partial r}$ and $X$ is tangent to $\Sigma$ and $(\Sigma,g_{\Sigma})$ is a $3$-dimensional $m$-quasi-Einstein metric. 
    \item If $\lambda + \frac{|X|^2}{m}\neq 0$ and $\lambda \neq 0$ then  $\lambda <0$, $M$ is diffeomorphic to $\mathbb{R}^4$ and the metric is isometric to 
    \[ g = dr^2+ e^{-2c r} dx^2 + e^{2cr}dy^2 + (dz + 2cx dy)^2 \]   where $c=\sqrt{-\lambda/2}$.
\end{enumerate}

 \end{theorem}

 \begin{proof}
Let $K = \frac{X}{|X|}$ be a unit Killing field and then take a frame $\{K, V, E_1, E_2\}$ as above.  Then
\[ \Ric(K,K) = 2b^2 =  \lambda + \frac{|X|^2}{m},\]
so in case 1.), $b=0$, $K$ is a parallel field, and we have the described splitting.   Otherwise, we have  $b \neq 0$ and we can apply Lemma \ref{Lemma:Global} to write $(M,g)$ as $(\mathbb{R} \times \Sigma^3, dr^2 + g_r)$ and $V=\nabla r$.  Then we  consider the shape operator of $\{r\} \times \Sigma \subset M$, $S= \nabla \nabla r$.  We know from Lemma \ref{Lemma:Global} that $S(K)=0$ and $S$ is trace free.   By the radial curvature equation, $S$ satisfies the Riccati-type equation
\[ \nabla_{\nabla r} S + S^2 = -R(\cdot, \nabla r) \nabla r.\]
By tracing this equation and using that $S$ is trace free we obtain that 
\begin{equation} \label{eqn TraceS} |S|^2 = - \Ric(\nabla r, \nabla r). \end{equation}
At each point we can complete $K$ to an orthonormal basis $\{K, E_1, E_2\}$ that diagonalizes $S$
\[ S(K) = 0 \qquad S(E_1) = \mu_1 E_1 \qquad S(E_2) = \mu_2E_2. \]
Since $\tr(S) = 0$, we have $\mu_1= -\mu_2$.  Then (\ref{eqn TraceS}) along with the quasi-Einstein equation gives us that $2\mu_1^2 = -\lambda. $ This implies that $\lambda \leq 0$, and that
\[ \mu_1 \equiv -\sqrt{ \frac{-\lambda}{2}} \qquad \mu_2 \equiv \sqrt{ \frac{-\lambda}{2}}. \]

If $\lambda=0$, then $S=0$ and $V$ is a parallel field, giving that the metric must split as a product as in case 2.).  

If  $\lambda<0$ then $\mu_1 \neq \mu_2$ and the eigen-distributions corresponding to the eigenvalues $\mu_1$ and $\mu_2$ form line bundles over the manifold and thus we can choose smooth sections giving a global smooth orthonormal frame of eigenvectors of $S$ on the manifold $\{K, E_1, E_2, V\}$.  Since $E_1, E_2 \perp \mathrm{span}\{K, V\}$ $\{E_1, E_2\}$ forms an orthonormal basis for the span of $\phi$ so we have $\nabla_{E_1} K = bE_2$ and $\nabla_{E_2} K = -bE_1. $ We can also assume that $b>0$ by possibly switching $E_1$ to $-E_1$. 

Now we wish to determine the Lie brackets in this basis.  First, consider $[E_1, E_2]$. By Proposition \ref{Prop:Killing Calc} 1.). $g([E_1, E_2], K)=-2b$ and by Lemma \ref{Lem:EigenRic} $[E_1, E_2] \perp V$.  Now  consider the Codazzi equation for the level set of $r$, plugging in the tangent vectors $E_1, E_2, E_i$
\begin{eqnarray*}
    R(E_1, E_2, E_i, V) &=& -g((\nabla_{E_1} S)(E_2),E_i) + g((\nabla_{E_2} S)(E_1), E_i) \\
    &=& -g((\nabla_{E_1} (S (E_2)),E_i) + g (S (\nabla_{E_1}E_2),E_i) \\ && \quad +g(\nabla_{E_2} (S(E_1)), E_i) - g(S(\nabla_{E_2}E_1), E_i) \\
&=& -\mu_2g(\nabla_{E_1} E_2, E_i) + \mu_i g(\nabla_{E_1} E_2, E_i) \\&& + \mu_1g(\nabla_{E_2}E_1, E_i) - \mu_ig(\nabla_{E_2} E_1, E_i)
\end{eqnarray*}
Since $g(\nabla_{E_j} E_k, E_k) = \frac{1}{2} D_{E_j} ||E_k||^2 = 0$ this gives 
\[ R(E_1, E_2, E_1, V) = (\mu_1 - \mu_2) g([E_1, E_2], E_1) \qquad R(E_1, E_2, E_2, V) = (\mu_2 - \mu_1) g([E_1, E_2], E_2).\]
On the other hand, both these curvature terms are zero because, 
\begin{eqnarray*}
    0 &=& \Ric(E_1, V) = R(E_1, E_2, E_2, V) + R(E_1, K, K, V) \\
    0 &=& \Ric(E_2, V) = R(E_2, E_1, E_1, V) + R(E_2, K, K, V)
\end{eqnarray*}
and by Proposition \ref{Prop:Killing Calc} 2.), $R(E_i, K, K, V)= 0$.  Then, since $\mu_1 \neq \mu_2$, we have $0=g([E_1, E_2], E_1) = g([E_1, E_2], E_2)$, combined with the above this implies that $[E_1, E_2]=-2bK. $ 

Now from Proposition \ref{Prop:Killing Calc} we also have that $[K, E_1]=pE_2$ and $[K, E_2]=-pE_1$.  We wish to show that $p=0$. To see this consider the Codazzi equation for the triple $(K, E_2, E_1)$, 
\begin{eqnarray*}
R(K, E_2, E_1, V) &=& -g((\nabla_{K} S)(E_2),E_1) + g((\nabla_{E_2} S)(K), E_1) \\
&=& -g((\nabla_{K} (S (E_2)),E_1) + g (S (\nabla_{K}E_2),E_1) \\ && \quad +g(\nabla_{E_2} (S(K)), E_1) - g(S(\nabla_{E_2}K), E_1) \\
&=& -\mu_2g(\nabla_K E_2, E_1) + g(\nabla_K E_2, S(E_1)) - g(\nabla_{E_2} K, S(E_1))\\
&=& -\mu_2g(\nabla_K E_2, E_1) + \mu_1g(\nabla_K E_2, E_1) + b \mu_1 \\
&=& 2\mu_1 g(\nabla_K E_2, E_1) + b \mu_1.
\end{eqnarray*}
On the other hand, in the proof of Proposition \ref{Prop:Killing Calc}  we showed  that 
\[ R(K, E_2, E_1, V) = -bg(\nabla_{E_2} E_2, V) = bg(E_2, \nabla_{E_2} V) = -b \mu_1. \]  So we have 
\[ 2 g(\nabla_K E_2, E_1) = -2b \]
However, by Koszul's formula, 
\begin{eqnarray*}
2g(\nabla_K E_2, E_1) &=& g([K, E_2], E_1) - g([E_2, E_1], K) + g([E_1, K], E_2)  \\
&=& -2p -2b
\end{eqnarray*}
So $p=0$.

Putting this together, we obtain that $\{K, E_1, E_2\}$ is an orthonormal frame for $(\Sigma, g_0)$ such that the Lie brackets are 
\[ [K, E_1] = [K, E_2]=0 \qquad  [E_1, E_2]=-2bK.\]
Note also that the metric $(\Sigma, g_0)$ is complete as $\Sigma$ is the level set of the continuous function $r$ so a closed submanifold of the complete manifold $(M, g)$, moreover, $\Sigma$ is simply connected since $M$ is. An orthonormal frame with constant structure constants in that basis defines a Lie algebra which gives a complete simply connected manifold a unique Lie group structure (see for example p. 252 of \cite{Perrone} or Chapter 20 of \cite{Lee}).  This then implies that $(\Sigma, g_0)$ is isometric to a left-invariant metric on the Heisenberg group, with $\{K, E_1, E_2\}$ a basis of left-invariant vector fields.

For each $r$, let $R^r$ tensor be the curvature of the metric $(\Sigma, g_r)$. The Gauss equation which says that for $X,Y, Z, W$ tangent to $\{r\} \times \Sigma$
\[ g_r(R^r(X, Y)Z, W)= g(R(X, Y)Z, W) + g(S(X), W)g(S(Y), Z) - g(S(X), Z)g(S(Y), W) \]
implies that 
\begin{eqnarray*} 
g_r(R^r(K, E_i)E_i, K) &=&  g(R(K, E_i)E_i, K) = b^2\\
g_r(R^r(E_1, E_2)E_2, E_1) &=&  g(R(E_1, E_2)E_2, E_1) + \frac{\lambda}{2}.
\end{eqnarray*}
So that
\begin{eqnarray*}
\Ric ^r(K,K) &=& 2 b^2\\
\Ric ^r(E_i, E_i) &=& b^2 + \frac{\lambda}{2} + g(R(E_1, E_2)E_2, E_1) = \Ric(E_i, E_i) = \lambda. 
\end{eqnarray*}

 This then determines $b$ in terms of $\lambda$, as  since $g_0$ is the Heisenberg metric, the calculations in Proposition \ref{Prop:3D mqe metrics} show that, 
\[ g(R^0(E_1, E_2) E_2, E_1)=-3b^2\]
So that by the Gauss equation, 
\[ \lambda = \Ric(E_i, E_i) = -2b^2 \]
so $b = \sqrt{-\frac{\lambda}{2}} $

To finish the proof we want to determine the curvature tensor in the $V$ direction.  By the quasi-Einstein equation,  $\Ric(E_1,E_1) = \Ric(E_2, E_2)$, which is equivalent to $R(E_1, V, V, E_1) = R(E_2, V, V, E_2)$ as 
\begin{eqnarray*}
 \Ric(E_1,  E_1) &=& R(E_1, K, K, E_1) + R(E_1, V, V, E_1) +R(E_1, E_2, E_2, E_1 ) \\
    &=& b^2 + R(E_1, V, V, E_1) +R(E_1, E_2, E_2, E_1 )\\
     \Ric(E_2,  E_2) &=& R(E_2, K, K, E_2) + R(E_2, V, V, E_2) +R(E_2, E_1, E_1, E_2 ) \\
    &=& b^2 + R(E_2, V, V, E_2) +R(E_2, E_1, E_1, E_2 ). 
\end{eqnarray*}
Since 
\begin{eqnarray*}
    \lambda = \Ric(V,V) &=& R(V, K, K, V) + R(V, E_1, E_1, V) + R(V, E_2, E_2, V) \\
    &=& R(V, E_1, E_1, V) + R(V, E_2, E_2, V),
\end{eqnarray*}
we also have $\frac{\lambda}{2}=R(V, E_1, E_1, V)=R(V, E_2, E_2, V)$.  Since $\Ric(E_1, E_2) = 0$, we also have
\begin{eqnarray*}
    0 = R(E_1, V, V, E_2) + R(E_1, K, K, E_2).
\end{eqnarray*}
By Proposition \ref{Prop:Killing Calc} 2.), $R(E_1, K, K, E_2)=0$ so $R(E_1, V, V, E_2)=0$. By Proposition \ref{Prop:Killing Calc} 2.) we also have $R(E_i, V,V,K)=0$. So $ R(E_i,V)V = \frac{\lambda}{2} E_i$. 

From this is follows that $\nabla_{\nabla r} E_i=0$. To see this,  from the radial curvature equation we have that 
\begin{eqnarray*}
 -\frac{\lambda}{2} E_i = -R(E_i, \nabla r) \nabla r &=& (\nabla_{\nabla r} S)(E_i) + S^2(E_i)\\
 &=& (\nabla_{\nabla r} S)(E_i) - \frac{\lambda}{2}E_i.
\end{eqnarray*}
So $(\nabla_{\nabla r} S)(E_i)=0.$ This implies that 
\[ 0 = \nabla_{\nabla r}(S(E_i)) - S(\nabla_{\nabla r} E_i) \quad  \Leftrightarrow\quad S(\nabla_{\nabla r} E_i) = \mu_i \nabla_{\nabla r} E_i.\]
So $\nabla_{\nabla r} E_i$ is an eigenvector of $S$ with eigenvalue $\mu_i$. This implies that $\nabla_{\nabla r} E_i \parallel E_i$.  But since $g(\nabla_{\nabla r} E_i, E_i) = \frac12 D_{\nabla r} ||E_i||^2 = 0$, this implies that $\nabla_{\nabla r} E_i = 0. $

 Now we are ready to see the form of the metric explicitly. Let $c= \sqrt{-\frac{\lambda}{2}}$ so that $\mu_1 = -c$ and $\mu_2=b = c$. Switch to local coordinates on $(\Sigma, g_0)$. The Heisenberg group is diffeomorphic to $\mathbb{R}^3$ and we give local coordinates $\left\{ \frac{\partial}{\partial x}, \frac{\partial}{\partial y}, \frac{\partial}{\partial z} \right \}$ on the slice $\{0\} \times \Sigma$  such that 
\[ E_1|_{(0, q)} = \frac{\partial}{\partial x} \quad E_2|_{(0,q)} = \frac{\partial}{\partial y} - 2cx \frac{\partial}{\partial z} \quad K|_{(0,q)} = \frac{\partial}{\partial z}.\]
For notational purposes, we will also label $K=E_3$.  The dual co-frame to $\{ E_1|_{(0, q)}, E_2|_{(0,q)}, E_3|_{(0, q)}\}$ is  $\{ dx,  dy, dz + 2cx dy\}$ so the Heisenberg metric in these local coordinates at $r=0$ is 
\[ g_0 = dx^2 + dy^2 + (dz + 2cx dy)^2. \]
Extend these coordinate vector fields to all of $M$ by defining \[ U_1 = \frac{\partial}{\partial x} \quad U_2 = \frac{\partial}{\partial y} - 2cx \frac{\partial}{\partial z} \quad U_3 = \frac{\partial}{\partial z} \]
Since they are local coordinates, $\left[\frac{\partial}{\partial r},U_i\right]=0$ for all $r$.  Let $\gamma$ be a geodesic of the form $\gamma(r) = (r, q)$ and let $U_i(r)$ be the restriction of $U_i$ to this geodesic. Then $U_i(r)$ satisfies 
\[ \nabla_{\frac{\partial}{\partial r}} U_i = S(U_i)  \qquad U_i(0)=E_i(0,q).  \]
This is a system of ODEs along the normal geodesic, by uniqueness of solutions, we must have
\[ U_1(r) = e^{-c r} E_1|_{(r,q)} \qquad U_2(r) = e^{c r} E_2|_{(r,q)} \qquad U_3(r) = E_3(r)= K|_{(r,q)}.\]
Note that the right hand side is a solution to the system of ODEs  because $\nabla_{\nabla r} E_i=0$. Then we have that 
\[ g_r(U_1, U_1) =  e^{-2c r}, \qquad g_r(U_2, U_2) =  e^{2c r},  \qquad g_r(U_3, U_3) = 1, \qquad g_r(U_i, U_j) = 0 \quad i\neq j. \]
This then tells us that 
\[ g = dr^2+ e^{-2c r} dx^2 + e^{2c r}dy^2 + (dz + 2cx dy)^2. \]
as claimed. 
\end{proof}

\begin{remark}  \label{rem:4Dmetric}
From the proof of the theorem we can also see that the metric $(\mathbb{R}^4, h)$ where 
    \[ h = dr^2+ e^{-2c r} dx^2 + e^{2c r}dy^2 + (dz + 2cx dy)^2 \] 
is isometric to the left-invariant metric on a solvable Lie group.  We have the global orthonormal frame $\{V, K, E_1, E_2\}$ where, in terms of local coordinates 
\[ V = \frac{\partial}{\partial r}  \quad E_1 = e^{cr} \frac{\partial}{\partial x} \quad E_2 = e^{-cr}\left(\frac{\partial}{\partial y} - 2cx \frac{\partial}{\partial z}\right) \quad K = \frac{\partial}{\partial z} \]
and $c= \sqrt {-\frac{\lambda}{2}}.$   Then we can compute that the non-zero Lie brackets in this basis are 
 \[ [V, E_1] = cE_1 \quad [V, E_2] = -cE_2 \quad [E_1, E_2] = -2cK.\]
 So  we have a frame with constant structure constants which again gives that the manifold is isometric to a left-invariant metric on a Lie group.  If we set $\overline{V}=\frac{V}{c}$ and $\overline{K} = -2cK$ we obtain 
 \[ [\overline{V}, E_1] = E_1 \quad [\overline{V}, E_2] = -E_2 \quad [E_1, E_2] = \overline{K}.\]
 Which shows the Lie algebra is isomorphic to $Sol_1^4$, see page 350 of \cite{IJL}.

We can also see this Lie group structure explicitly.  On the $\mathbb{R}^3$ spanned by $x, y, z$, we can write the 3-dimensional Heisenberg product as 
 \[ (x, y, z) \cdot (x', y', z') = (x+x', y+y', z + z' - 2 c xy').\]
 Let $\phi_r(x, y, z) = (e^{cr} x, e^{-cr} y, z)$. The $\phi_r$ is a one-parameter family of automorphisms of $H_3$.  Then, we can form the semi-direct product $G= \mathbb{R} \ltimes_{\phi} H_3 $ with product structure
 \[ (r, q) \cdot (r', q') = (r+r', q \cdot \phi_r(q')). \]
 A simple calculation shows that the frame $\{ V, K, E_1, E_2\}$ is left-invariant under this product, showing the metric is a left-invariant metric on $G= \mathbb{R} \ltimes_{\phi} H_3$.  The Lie algebra of $G$ can then be written as $\mathfrak{g} = \mathbb{R} \ltimes_{D}\mathfrak{h}^3$ where $D$ is the diagonal derivation $D=(c, -c, 0)$.  
 
Thus the metric is isometric to a left-invariant metric for the simply connected Lie group with Lie algebra $Sol_1^4$. The existence of the $m$-quasi Einstein metric on this Lie group was established by the second author in \cite[Theorem 1.7]{Val26}. 
\end{remark}

We now show how Theorem \ref{Thm: rigidity} implies Theorems \ref{Thm:4Dclassify} and \ref{Thm:4Dcompact} from the introduction. 

\begin{proof}[Proof of Theorem \ref{Thm:4Dclassify}]
Let $(M^4,g,X)$ be a complete simply connected $m$-quasi Einstein metric with $X\neq 0$ a constant length Killing field.  

If  $\lambda >0$ then by Theorem \ref{Thm: rigidity} we have $\lambda + \frac{|X|^2}{m} = 0$ and $g= ds^2+ g_N$ with $X$ a constant multiple of $\frac{\partial}{\partial s}.$ $\lambda + \frac{|X|^2}{m} = 0$ then also implies that $|X| = \sqrt{-m\lambda}$. This implies that $m<0$ and, by the quasi-Einstein equation, $g_N$ must be a $3$-dimensional Einstein metric with Einstein constant $\lambda$, which implies $(N, g_N)$ is a constant curvature $3$-sphere.  

If $\lambda = 0$ then,  since $X \neq 0$, $\lambda + \frac{|X|^2}{m} \neq 0$ so by Theorem \ref{Thm: rigidity} we have $M= \mathbb{R} \times \Sigma$ with product metric $dr^2 + g_{\Sigma}$.  By the quasi-Einstein equation $(\Sigma, g_{\Sigma})$ is a $3$-dimensional quasi-Einstein metric with $\lambda=0$.  By Theorem \ref{Thm:3D-Noncompact} and Proposition \ref{Prop:3D mqe metrics}, $\Sigma= SU(2)$ and 
\[ g_{SU(2)} = \frac{1}{b^2}\left( \frac{1}{2} (\sigma^1 \otimes \sigma^1 + \sigma^2 \otimes \sigma^2 ) + \sigma^3 \otimes \sigma^3 \right)\]
where the $b^2$ factor comes from rescaling so that $\Ric(K,K)=2b^2$ instead of $2$ as in Proposition \ref{Prop:3D mqe metrics}.  Then $2b^2 =\lambda + \frac{|X|^2}{m} = \frac{|X|^2}{m}$ so $m>0$ and $|X| = \sqrt{2mb^2}$. 

If $\lambda <0$ and $\lambda + \frac{|X|^2}{m} = 0$ then by Theorem \ref{Thm: rigidity}  $g= ds^2+ g_N$ with $X$ a constant multiple of $\frac{\partial}{\partial s}.$ $\lambda + \frac{|X|^2}{m} = 0$ also implies that $|X| = \sqrt{-m\lambda}$. This implies that $m>0$ and, by the quasi-Einstein equation, $g_N$ must be a $3$-dimensional Einstein metric with Einstein constant $\lambda$, which implies $(N, g_N)$ is a hyperbolic space.

If $\lambda <0$ and $\lambda + \frac{|X|^2}{m} \neq 0$ then by Theorem \ref{Thm: rigidity} $(M,g)= (\mathbb{R}^4, h)$. Since $\Ric(K,K) = 2b^2 = \lambda + \frac{|X|^2}{m}$, we must have $m>0$ and $X$ is a multiple of $\frac{\partial}{\partial z}$.  Since $b^2 = \frac{-\lambda}{2}$ we get $|X|= \sqrt{-2\lambda m}$.  \end{proof}

\begin{proof}[Proof of Theorem \ref{Thm:4Dcompact}]
Let $(M^4,g,X)$ be a compact $m$-quasi Einstein metric with $X\neq 0$ and constant scalar curvature.  By  \cite[Theorem 4.2]{Ghosh} $X$ is a constant length Killing field.  Let $(\widetilde{M}, \widetilde{g})$ be the universal cover of $(M,g)$ with covering metric and $\widetilde{X}$ the pullback of $X$ to $\widetilde{M}$.  Then since the covering map is a local isometry, $(\widetilde{M}, \widetilde{g}, \widetilde{X})$ is a simply connected $4$-dimensional quasi-Einstein metric with $\widetilde{X}$ a constant length Killing field.  Apply Theorem \ref{Thm: rigidity} to $(\widetilde{M}, \widetilde{g}, \widetilde{X})$.  Then, by covering space theory,  $M=\widetilde{M}/\Gamma$ where $\Gamma$ is a discrete subgroup of the isometry group. 

This says directly that $(M,g)$ is geometric except in the case $\lambda =0$ when the metric $\widetilde{g}=dr^2 + g_{SU(2)}$.  However, in this case, $\mathrm{Isom}(SU(2)) \subset \mathrm{Isom}(S^3)$, as we can write the metric on $SU(2)$ as  $g = \frac{1}{2} \left(\sigma^1 \otimes \sigma^1 + \sigma^2 \otimes \sigma^2 \right)+ \sigma^3 \otimes\sigma^3  $ and since isometries must preserve the Ricci eigenspaces, it must preserve the distributions spanned by  $\{e_1, e_2\}$ and $\{e_3\}$ respectively.  Then the restriction of the isometry to $\{e_1, e_2\}$must preserve $\sigma^1 \otimes \sigma^1 + \sigma^2 \otimes \sigma^2$ and the restriction to $\{e_3\}$ preserves $\sigma^3 \otimes\sigma^3$.  Since we can write the round metric on $S^3$ as $\sigma^1 \otimes \sigma^1 + \sigma^2 \otimes \sigma^2 + \sigma^3 \otimes\sigma^3$, this shows that any isometry of $g_{SU(2)}$ is also an isometry of the round sphere. 
\end{proof}

Not all quotients of the above geometries will admit a quasi-Einstein metric  because the constant length Killing field on the universal cover must descend to the quotient.  In the cases when $\lambda>0$ and $\lambda=0$, in the next two examples we analyze the structure of the  quotients of $\mathbb{R} \times S^3$ that admit quasi-Einstein metrics. 
\begin{example}  \label{ex:lambda>0}
If $\lambda > 0$ then $(\widetilde{M}, \widetilde{g})$ is isometric to the product metric, $\mathbb{R} \times S^3$ with the metric on $S^3$ of constant curvature and $m<0$. Then $M =(\mathbb{R}\times S^3)/\Gamma$ where $\Gamma$ is a discrete group of isometries of $(\widetilde{M}, \widetilde{g})$ acting freely.  From Theorem \ref{Thm: rigidity}, $\widetilde{X}$ is a parallel field in the $\mathbb{R}$ direction.  Thus, in order for the quasi-Einstein structure to be well defined on the quotient, we need $\Gamma$  to preserve the parallel field.  Since any isometry must map the flat factor to the flat factor, the isometry group splits $\mathrm{Isom}(\mathbb{R} \times S^3) = \mathrm{Isom}(\mathbb{R}) \times \mathrm{Isom}(S^3)$, so we can write any $\gamma \in \Gamma$ as $\gamma= (\gamma_1, \gamma_2)$ where $\gamma_1\in \mathrm{Isom}(\mathbb{R})$ and $\gamma_2 \in \mathrm{Isom}(S^3)$. Then for any $\gamma \in \Gamma$,  $\gamma_1(r) = \varepsilon r + c_{\gamma}$ where $\varepsilon = \pm 1$.  Preserving the parallel field is then equivalent to $\varepsilon=1$.  Then the map $\tau:\Gamma \to \mathbb{R}$, $\gamma \to c_{\gamma}$ gives a group homomorphism.  This map is proper since $\mathrm{Isom}(S^3)$ is compact, so its image must be a discrete subgroup of $\mathbb{R}$. Note that $\tau\neq 0$ since the quotient must be compact so the image must be cyclic of the form $c\mathbb{Z}$ for some $c\in \mathbb{R}$. Take $\gamma_0\in \Gamma$ that maps to the generator,  $\tau(\gamma_0)=c$ and let $\phi =\pi(\gamma_0)$, where $\pi$ is the projection onto $\mathrm{Isom}(S^3)$.   Let $\Gamma_1$ be $\ker(\tau)$ so that $\Gamma_1$ is a discrete group of isometries of $S^3$ acting freely.  Let $N=S^3/\Gamma_1$, which is a $3$-dimensional spherical space form. Then $M$ has the structure  
\[ M = (\mathbb{R} \times S^3)/\Gamma= (\mathbb{R}\times N)/\{(r,p) \sim (r+c, \phi(p))\}\]
With metric $dr^2 + g_{N}$ where $g_{N}$ is the constant curvature metric on $N$.  This gives $M$ the structure of a flat fiber bundle over base  $S^1 = \mathbb{R}/c\mathbb{Z}$ with fiber $N$. The  metric then makes the projection onto the $S^1$ a Riemannian submersion with totally geodesic fibers.   
\end{example}

\begin{example} \label{ex:lambda=0}
    If $\lambda=0$, then  $(\widetilde{M}, \widetilde{g})$ is isometric to the product metric, $\mathbb{R} \times SU(2)$ with the Berger sphere metric on $SU(2)$ as in Theorem \ref{Thm: rigidity}.  However, in this case, $\widetilde{X}$ is a Killing field in the $SU(2)$ factor instead of the parallel field. Nevertheless, any isometry still maps the flat factor to the flat factor, so $\mathrm{Isom}(\mathbb{R} \times SU(2)) = \mathrm{Isom}(\mathbb{R}) \times \mathrm{Isom}(SU(2))$, and write  $\gamma \in \Gamma$ as $\gamma= (\gamma_1, \gamma_2)$ where $\gamma_1\in \mathrm{Isom}(\mathbb{R})$ and $\gamma_2 \in \mathrm{Isom}(SU(2))$.  Now, $\mathrm{Isom}(SU(2)) = U(2) \rtimes \mathbb{Z}_2$, where the $\mathbb{Z}_2$ acts by complex conjugation and $U(2)$ acts via
    \[ U(2) \cong \frac{SU(2) \times U(1)}{\pm (1,1)} \qquad  (A, e^{is}) \cdot q = A q \exp(se_3)^{-1}\]
    where on the right hand side $A$ acts by left multiplication and $\exp(se_3)^{-1}$ is the $1$-parameter group of isometries created by the Killing field $e_3$, acting on the right.  In order for the Killing field to be well defined on the quotient, we also need $d\gamma_2(e_3)=e_3$. Using the eigenvalue structure of the Ricci tensor of the metric $g_{SU(2)}$, we know that $d\gamma_2(e_3) = \pm e_3$.  Complex conjugation takes $e_3$ to $-e_3$.  On the other hand, from the description of $U(2)$ above as acting by left multiplication and exponentiation, we can see that any element of $U(2)$ must be in the identity connected component of $\mathrm{Isom}(SU(2))$ so all the elements in $U(2)$ map $e_3 \to e_3$, therefore we can identify the projection $\pi$ as a group homomorphism $\pi:\Gamma \to U(2)$.  
    
  For any $\gamma \in \Gamma$,  $\gamma_1(r) = \varepsilon r + c_{\gamma}$ where $\varepsilon = \pm 1$.  Let $\Gamma_0 \subset \Gamma$ be the subgroup of $\Gamma$ such that $\varepsilon=1$.  $\Gamma_0$ has index at most $2$ in $\Gamma$.  Therefore, $M_0 = (\mathbb{R} \times SU(2))/\Gamma_0$ is either equal to or a double cover of $M$.  Then the same argument as in the $\lambda>0$ case gives that $M_0$  is a flat fiber bundle over base  $S^1 = \mathbb{R}/c\mathbb{Z}$ with fiber $N$. The metric is $dr^2 + g_{N}$ but $g_{N}$ is the quotient of $g_{SU(2)}$ instead of the constant curvature metric.  Alternatively, since the group $\Gamma$ must preserve the Hopf fibration, $M_0$ has the structure of a circle bundle with vertical fiber in the $e_3$ direction and base a quotient of $S^1\times S^2$. 
\end{example}

\begin{remark}
    Putting the two previous examples together we can see that if $M$ is a smooth manifold modeled on $\mathbb{R} \times S^3$ and if the discrete group of isometries $\Gamma$ preserves both the $\mathbb{R}$ direction and the vector $e_3$, then the manifold admits an $m$-quasi Einstein metric with $\lambda >0$ and $m<0$ and  a different $m$-quasi Einstein metric with $\lambda = 0$ and $m>0$.
\end{remark}

\begin{example} In the case of compact quotients of $Sol_1^4$,  in addition to the semi-direct product structure with the Heisenberg group described above, we also note that the Lie algebra of the center is spanned by $K$ and the quotient by the center is isomorphic the $3$-dimensional non-nilpotent solvable Lie algebra, $Sol^3$. If $\Gamma$ is a discrete group of isometries acting freely on $Sol_1^4$, and it preserves $K$, it implies that $\Gamma$ acts by translation on the orbit of $K$, so it then induces an isometric action on $Sol^3$ which could have finite isotropy. This implies that the quasi-Einstein metric in this case has the structure of a circle bundle over an orbifold that is modeled on $Sol^3$.  As we mention in the introduction, the compact quotients of this geometry are classified in \cite{LT, Thuong}. 
\end{example}

\section{Left-invariant Killing fields on $4$-dimensional Lie groups}

In this section we apply the results of the previous section to left-invariant metrics of $4$-dimensional Lie groups that admit a left-invariant Killing field.  In dimension three, we showed in  Proposition \ref{Prop:3D Lie Algebra} that there are six $3$-dimensional Lie groups that admit such a left-invariant metric and, in Proposition \ref{Prop:3D mqe metrics}, showed that every left-invariant metric with a left-invariant Killing field in dimension three is also quasi-Einstein.  

The situation in dimension 4 is more complicated.  It is not true that every left-invariant metric in $4$ dimensions admitting a left-invariant Killing field is quasi-Einstein.  A simple example is the isometric product of a $3$-dimensional quasi-Einstein metric with $\lambda \neq 0$ and the real line, with $K$ a parallel field.  Taking $K$ to be the sum of the Killing field on the 3D factor with the parallel field gives a further example with a left-invariant Killing field that is not even an eigenvector for the Ricci tensor.  More broadly, recall that a left-invariant vector field, $K$, is Killing if and only if $\ad_K$ is skew-symmetric with respect to the metric.  So,  vectors in the Lie algebra of the center of $G$ are Killing with respect to all left-invariant metrics. The unique indecomposable nilpotent $4$-dimensional Lie algebra has non-trivial center thus  every left-invariant metric has a left-invariant Killing field, but none are quasi-Einstein by Theorem \ref{Thm: rigidity}.  The $4$-dimensional Lie algebras with non-trivial center are classified, a product with Euclidean factor is one possibility, but there are also three families that have non-trivial center which are indecomposable, only one of them admits a quasi-Einstein metric by Theorem \ref{Thm: rigidity}. 

Nevertheless, in this section we will describe the left-invariant metrics on $4$-dimensional simply connected Lie groups that admit a left-invariant Killing field that is not in the Lie algebra of the center as well as the simply connected Lie groups and  left-invariant metrics that have a left-invariant Killing field that is an eigenvector of the Ricci tensor. 

As above, we will take the approach of studying these examples through the structure of the skew-symmetric endomorphism $\phi$.  Assume that $K$ is a left-invariant Killing field for a left-invariant metric on a $4$-dimensional Lie group. As before we can take an orthonormal left-invariant frame  $\{ K, V, E_1, E_2\}$ such that
\[ \nabla_K K = \nabla_V K = 0 \quad \nabla_{E_1} K = bE_2 \quad \nabla_{E_2} K = - bE_1 \]
for some constant $b$. If $b=0$ then $K$ is a parallel field, and the metric will split as a product metric on $\Sigma\times \mathbb{R}$ where $\Sigma$ could be any three-dimensional Lie group with a left-invariant metric. 

If $b \neq 0$ from Proposition \ref{Prop:Killing Calc}, we have that $[K,V]=0$, $[V, E_i] \perp K$, $[E_1, E_2] = -2bK + U$ for some  $U \perp K$,  and 
\[ [K, E_1]=pE_2 \quad [K, E_2]=-pE_1\]
for some constant $p$.  Then $K$ is in the Lie algebra of the center if and only if $p=0$. In the case where $p\neq 0$ applying the Jacobi identity gives the following reduction. 
\begin{proposition} \label{Prop:NotCenter}
Let $(\Omega,g)$ be a left-invariant Riemannian metric on a $4$-dimensional Lie group that admits a left-invariant Killing field $K$.  If $K$ is not parallel and not in the Lie algebra of the center, then there is an orthonormal basis $\{K, V, E_1, E_2\}$ such that 
\begin{eqnarray*}
    [K,V]=0 \quad [K, E_1] = pE_2 \quad [K, E_2]=-pE_1 \\ {}
    [V, E_1]=qE_2 \quad [V, E_2]=-qE_1 \quad [E_1, E_2]=-2bK-2aV
\end{eqnarray*}
for some constants $a, b, p, q$, with $b\neq 0$ and $p\neq 0$. 
\end{proposition}

\begin{proof}
    We write 
\begin{eqnarray*}
    [V, E_1] = q_1^1 E_1 + q_1^2 E_2 + q_1^3 V \quad [V, E_2] = q_2^1 E_1 + q_2^2 E_2 + q_2^3 V \\  {}
    [E_1, E_2]= a_1^1 E_1 + a_1^2 E_2 + a_1^3 V - 2bK
\end{eqnarray*}
Applying the Jacobi identity to the triple  $E_1, E_2, K$ gives us 
\begin{eqnarray*}
    0 &=& [[K, E_1],E_2] + [[E_1, E_2], K] + [[E_2, K], E_1]\\
    &=&[a_1^1 E_1 + a_1^2 E_2 + a_1^3 V - 2bK, K]\\
    &=& -a_1^1p E_2 + a_1^2pE_1
\end{eqnarray*}
So $a_1^1=a_1^2=0.$
 Applying the Jacobi identity to the triple  $K, E_1, V$ also gives us 
 \begin{eqnarray*}
     0 &=&  [[K, E_1],V] + [[E_1, V], K] + [[V, K], E_1] \\
     &=& p[E_2, V] - (q_1^1 [E_1,K] + q_1^2[E_2,K]\\
     &=& -p(q_1^2+ q_2^1) E_1 + p(q_1^1 - q_2^2) E_2 - pq_2^3 V
 \end{eqnarray*}
 So $q_1^2 = -q_2^1$ $q_1^1=q_2^2$ and $q_2^3=0$. 
 Similarly the triple $K, E_2, V$ gives the same first two equations, but also gives $q_1^3=0.$ Now set $q_1^2=q$ and $q_1^1=r$.  From the above reductions we have 
 \begin{eqnarray*}
    [V, E_1] = rE_1 + q E_2  \quad [V, E_2] = -q E_1 + r E_2 \quad [V,K]=0  \\  {}
    [E_1, E_2]=  a_1^3 V - 2bK \quad [K, E_1]=pE_2 \quad [K, E_2]=-pE_1.
\end{eqnarray*}
Finally, the triple $E_1, E_2, V$ gives us 
 \begin{eqnarray*}
     0 &=&  [[E_1, E_2],V] + [[E_2, V], E_1] + [[V, E_1], E_2] \\
     &=& -r [E_2, E_1] + r[E_1, E_2] \\
     &=& 2r[E_1, E_2].
 \end{eqnarray*}
 As $b\neq0$, $[E_1, E_2]\neq 0$ so $r=0$.  Setting $a_1^3=-2a$ then gives us the desired basis. 
\end{proof}
Using the basis obtained in the previous proposition we obtain the following rigidity result. 
\begin{theorem} \label{Thm:LIKill}
    Let $(\Omega,g)$ be a left-invariant Riemannian metric on a simply connected $4$-dimensional Lie group that admits a left-invariant Killing field $K$. Then either 
    \begin{enumerate}
        \item $(\Omega, g)$ is isometric to $(\mathbb{R} \times H, dr^2 + h)$ where $(H,h)$ is any $3$-dimensional Lie group with a left-invariant metric and $K = c \frac{\partial}{\partial r},$ for a constant $c$, 
        \item $(\Omega, g)$ is isometric to a product metric $(\mathbb{R} \times \Sigma, dr^2 + h)$ where $(\Sigma,h)$ is a $3$-dimensional Lie group that admits a left-invariant Killing field, $K'$ such that $K= K' + a \frac{\partial}{\partial r} $ for some constant $a$, or 
        \item $K$ is in the Lie algebra of the center of $\Omega$. 
    \end{enumerate} In particular, in case 1.) $K$ is always an eigenvector for the Ricci tensor and in case 2.) $K$ is an eigenvector for the Ricci tensor if and only if $K = K'$. 
\end{theorem}
\begin{proof}
    We wish to show that if we are not in cases 1.) or 3.), then we must be in case 2.).  If we are not in cases 1.) or 3.), then $K$ is not parallel and not in the Lie algebra of the center, so we can apply Proposition \ref{Prop:NotCenter}. Now observe from Proposition \ref{Prop:NotCenter} that $V$ is also a Killing field as $\ad_V$ is skew-symmetric.  Then anything in the span of $K$ and $V$ is also a Killing field.  Let 
    \[ \overline{K} =  \frac{1}{\sqrt{a^2+b^2}} \left( bK + aV\right) \quad \overline{V}= \frac{1}{\sqrt{a^2+b^2}} (aK - bV)\]
    So that $\{ E_1, E_2, \overline{V}, \overline{K}\}$ is also an orthonormal basis for the metric.  Now simple calculation shows  the brackets in this new basis simplify to
    \begin{eqnarray*}
        [\overline K, \overline V]=0 \quad [\overline K, E_1]=cE_2 \quad [\overline K, E_2]=-cE_1 \\ {}
        [\overline V, E_1]=dE_2 \quad [\overline V, E_2]=-dE_1 \quad [E_1, E_2]= -2(\sqrt{a^2+b^2})\overline{K}
    \end{eqnarray*}
    where $c=\frac{bp+aq}{\sqrt{a^2+b^2}}$ and $d=\frac{ap-bq}{\sqrt{a^2+b^2}}.$

    Then, it is easy to check that $d(\overline{V}^*)=0.$ So $\overline V$ is both a local gradient field and a Killing field, implying that the map  $u \to \nabla_u \overline{V}$ is both symmetric and skew-symmetric implying that $\overline{V}$ is parallel. (This can also be checked directly using Koszul's formula).  Then, we must have a splitting $(\Omega, g) = (\mathbb{R}\times \Sigma, dr^2 + h)$ with $\overline V = \frac{\partial}{\partial r}.$ Since $\overline K $ is orthogonal to $\overline V$, it is tangent to $\Sigma$.  From the definition of $\overline{K}$ and $\overline{V}$,
    \[ K =\frac{1}{\sqrt{a^2+b^2}}(b \overline K + a \overline V).\]
    So if we set $K'=\frac{b \overline K }{\sqrt{a^2+b^2}}$ we get that $K=K'+\frac{a \overline V}{\sqrt{a^2+b^2}}$ and we have proven we are in case 2.). To see the last part about the eigenvector for the Ricci tensor, note that $\overline{K}$ is an eigenvector for the Ricci tensor, with eigenvalue $2 \left(a^2+b^2\right)$ which is positive since $b\neq 0$, and $\overline{V}$ is a null vector for $\Ric$.  Therefore, since $b\neq 0$, the only way that $K$ can be a Ricci eigenvector is for $a=0$. 
\end{proof}
Next we analyze the case where $K$ is in the center and is an eigenvector of the Ricci tensor. 

\begin{theorem} \label{Thm:4DLieEV} Let $(\Omega^4, g)$ be a Lie group with a left-invariant metric that supports a left-invariant vector field $K$ that is in the Lie algebra of the center and is an eigenvector for the Ricci tensor.  Then, either
\begin{enumerate}
    \item $K$ is a parallel field, 
    \item there is an orthonormal basis of the Lie algebra $\{K, V, E_1, E_2\}$ such that
    \begin{eqnarray*}
        [V, E_1] &=& rE_1 + sE_2 \\{}
        [V, E_2] &=& tE_1 -rE_2 \\{}
        [E_1, E_2] &=& -2bK 
    \end{eqnarray*}
    for some constants $b, r, s, t$ with $b\neq 0$, or 
    \item there is an orthonormal basis of the Lie algebra $\{K, V, E_1, E_2\}$ such that
    \begin{eqnarray*}
        [V, E_1] &=& sE_2 \\{}
        [V, E_2] &=& 0 \\{}
        [E_1, E_2] &=& dE_2 -2bK 
    \end{eqnarray*}
    for some constants $b, d, s$ with $b, d \neq 0$.  
\end{enumerate}
\end{theorem}

\begin{proof}
    We assume $K$ is not a parallel field, so $b\neq 0$. Since $K$ is an eigenvector of the Ricci tensor, from Lemma \ref{Lem:EigenRic} we have that $d(V^*)=0$.  This tells us that the Lie algebra has non-zero brackets of the form 
    \begin{eqnarray*}        
        [V, E_1] &=& rE_1 + sE_2 \\{}
        [V, E_2] &=& tE_1 + uE_2 \\{}
        [E_1, E_2] &=& \alpha E_1 + \beta E_2 -2bK 
    \end{eqnarray*}
    Now the argument breaks into two cases.  The first case is when $\alpha=\beta=0. $

    Then we apply the Jacobi identity to the triple $V, E_1, E_2$,
    \begin{eqnarray*}
       0 &=& [[V, E_1], E_2] + [[E_1, E_2], V] + [ [E_2, V], E_1 ] \\ 
       &=& r[E_1, E_2] - u[E_2, E_1] \\
       &=& (r+u) [E_1, E_2]
    \end{eqnarray*}
    as $b\neq 0$, this implies that $u=-r$ and then the Lie algebra is in the form of case 2.). 

    Now assume that $\alpha^2 + \beta^2 \neq 0$.  The first step is to see that via a change of basis, we can assume that $\alpha=0$.  To see this, assume that $\alpha\neq 0$. If $\beta=0$ we can just switch $E_1$ and $E_2$ to obtain $\alpha =0$, which would only swap the sign of $b$.  So we can assume that both $\alpha, \beta \neq 0$.  Let 
    \begin{eqnarray*}
        \overline{E}_1 = \frac{1}{\sqrt{\alpha^2 + \beta^2}} \left( \beta E_1 - \alpha  E_2\right) \qquad \overline{E}_2 = \frac{1}{\sqrt{\alpha^2 + \beta^2}} \left( \alpha E_1 + \beta E_2\right).
    \end{eqnarray*}
    Note that $\{\overline{E}_1, \overline{E}_2\}$ is still an orthonormal pair with the same span as $\{E_1, E_2\}$ but now the bracket $[E_1, E_2]$ is simplified to 
    \[ [\overline{E}_1, \overline{E}_2] =  [E_1, E_2] = \sqrt{\alpha^2+\beta^2} \overline{E}_2 - 2bK  \]
    Setting $d=\sqrt{\alpha^2+\beta^2}$ and letting $E_1 = \overline{E}_1$ and $E_2 = \overline{E}_1$ we then have a basis such that 
    \begin{eqnarray*}        
        [V, E_1] &=& rE_1 + sE_2 \\{}
        [V, E_2] &=& tE_1 + uE_2 \\{}
        [E_1, E_2] &=& d E_2 -2bK 
    \end{eqnarray*}
    with $b,d \neq 0$.  Also note that the property that $\nabla_{E_1} K=bE_2$ and $\nabla_{E_2}K = -bE_1$ is preserved by this change of basis. In this case the Jacobi identity is 
     \begin{eqnarray*}
       0 &=& [[V, E_1], E_2] + [[E_1, E_2], V] + [ [E_2, V], E_1 ] \\ 
       &=& r[E_1, E_2] + d[E_2, V] - u[E_2, E_1] \\
       &=& (r+u)(dE_2 - 2bK) -d tE_1 - du E_2 \\
       &=& -dt E_1 + (r+u - du) E_2 -2b(r+u)K
    \end{eqnarray*}
    Since $b,d \neq 0$, we obtain $t=0$, $u=0$, $r=0$. Which gives us the basis as desired in case 3.) of the statement of the Theorem. 
    
\end{proof}


\begin{remark}
     For both the Lie algebras in Theorem \ref{Thm:4DLieEV},  $\mathfrak{g'} = \mathrm{span}\{E_1, E_2, K\}$ forms an ideal.  In case 2.) $\mathfrak{g'}=\mathfrak{h}_3$ and in case 3.) $\mathfrak{g'}=\mathfrak{aff}(1) \oplus \mathbb{R}$. The $4$-dimensional Lie algebra is then determined by the map $D = \ad_V(\cdot) = [V, \cdot]$, which is a derivation of $\mathfrak{g'}$ and the Lie group has the structure of a semi-direct product we denote $\mathbb{R} \ltimes_{D} \mathfrak{g'}$. So we have $ \mathbb{R}\ltimes_{D_1}\mathfrak{h}_3 $  and $ \mathbb{R}\ltimes_{D_2}\left(\mathfrak{aff}(1)\oplus \mathbb{R}\right)$  Where, in the basis $\{E_1, E_2, K\}$ 
    \[  D_1 = \left[\begin{array}{ccc} r& t & 0 \\ s & -r & 0 \\ 0 & 0 & 0 \end{array}\right] \quad \& \quad D_2 = \left[\begin{array}{ccc} 0& 0 & 0 \\ s & 0 & 0 \\ 0 & 0 & 0 \end{array}\right]. \]
  Thus the possible $D_1$ form a $3$-dimensional subalgebra of the algebra of derivations of $\mathfrak{h}_3$, which is, in general, $6$-dimensional.  
\end{remark}

To obtain an alternative proof of Theorem \ref{Thm:4Dclassify} in the special case of a left-invariant metric on a Lie group, we can then compute the Ricci tensor in each of these cases. 

\subsection{The Ricci tensor of $\mathbb{R}\ltimes_{D_2}\left(\mathfrak{aff}(1)\oplus \mathbb{R}\right)$}

We have orthonormal basis of the Lie algebra $\{K, V, E_1, E_2\}$ such that
    \begin{eqnarray*}
        [V, E_1] &=& sE_2 \\{}
        [V, E_2] &=& 0 \\{}
        [E_1, E_2] &=& dE_2 -2bK.
    \end{eqnarray*}
where $b,d \neq 0$. From Koszul's formula, we can calculate the components of the connection from the Lie algebra structure constants. 
\begin{eqnarray*}
    \nabla_{E_1} K = bE_2 &\qquad& \nabla_{E_2} K = -bE_1\\
    \nabla_V V = \nabla_K K = \nabla_{E_1} E_1 = 0 &\qquad& \nabla_{E_2} E_2 = dE_1 \\
    \nabla_{E_1} V = - \frac{s}{2} E_2 = - \nabla_{V} E_1  &\quad& \nabla_{E_2} V = \nabla_V E_2 = - \frac{s}{2} E_2  \\
    \nabla_{E_1} E_2 = \frac{s}{2} V - bK &\qquad& \nabla_{E_2} E_1 = -dE_2 + \frac{s}{2} V + bK 
\end{eqnarray*}
It is then a straight-forward, but somewhat long,  computation to see that the Ricci tensor is 
\begin{eqnarray*}
        \Ric(K) = 2b^2K &\qquad& \Ric(V) = (sd)E_2 - \frac12 s^2 V \\ \Ric(E_1) = \left(-\frac{1}{2} s^2 - 2b^2 - d^2\right) E_1 &\qquad& \Ric(E_2) = \left(\frac{1}{2} s^2 - 2b^2 - d^2\right)E_2 + (sd)V.
\end{eqnarray*}
Then, we can see that if $V$ is an eigenvector for $\Ric$ then $s=0$ (since $d\neq 0$). But if $s=0$ then $V$ is a parallel field and then the semi-direct product is a product and is not quasi-Einstein. 

Alternately, we can compute the eigenvalues of the $\Ric$ tensor directly.  $K$ and $E_1$ are always eigenvectors with eigenvalues $2b^2$ and -$\frac{1}{2}s^2 - 2b^2-d^2$ respectively.  $V$ and $E_2$ are not eigenvectors in general, but the eigenvalues arising from the span of $\{V, E_2\}$ are 

\[ -b^2 - \frac{d^2}{2} \pm \frac12\sqrt{ (s^2 - 2b^2+d^2)^2 + 4s^2d^2} \]

\subsection{The Ricci tensor of $\mathbb{R}\ltimes_{D_1}\mathfrak{h}_3 $}

The Lie brackets are 
    \begin{eqnarray*}
        [V, E_1] &=& rE_1 + sE_2 \\{}
        [V, E_2] &=& tE_1 -rE_2 \\{}
        [E_1, E_2] &=& -2bK 
    \end{eqnarray*}
    for some constants $b, r, s, t$ with $b\neq 0$.
    Then 
    \begin{eqnarray*}
 \nabla_{E_1} K = \nabla_K E_1 = bE_2 \quad \nabla_{E_2} K = \nabla_K E_2 = -b E_1 \quad  \nabla_K V = \nabla_V K = 0\\
 \nabla_{V} V = \nabla_K K = 0   \quad \nabla_{E_1} E_1 =  r V \quad  \nabla_{E_2} E_2 = - r V \\
 \nabla_{E_1} E_2 = \frac12 \left( s + t\right)V - bK \qquad \nabla_{E_2}E_1 = \frac 12(s + t)V + bK \\
 \nabla_{E_1} V = -r E_1 - \frac12(s+ t)E_2\qquad \nabla_{E_2}V= -\frac12 (s + t)E_1 + rE_2 \\
 \nabla_V E_1  = \frac12 (s-t) E_2 \qquad \nabla_V E_2 = -\frac12 (s- t) E_1
\end{eqnarray*}
 and 
    \begin{eqnarray*}
        \Ric(K) = 2b^2K &\qquad& \Ric(V) = -\left(2r^2 + \frac{(s+t)^2}{2} \right) V\\ \Ric(E_1) &=& -\left(2b^2 +\frac{s^2 - t^2}{2}\right)E_1 + r(s-t) E_2\\ \Ric(E_2) &=&  r(s-t) E_1 -\left(2b^2 +\frac{t^2-s^2}{2}\right)E_2.
    \end{eqnarray*}

A necessary condition for a quasi-Einstein metrics  is that $E_1, E_2$ are eigenvectors, which occurs when either $s=t$ or $r=0$. 

Suppose first that $r=0$ but $s\neq t$.  Then, $\Ric(E_1, E_1) = \Ric(E_2, E_2)$ if and only if $s^2=t^2$, so, since $s\neq t$ we must have $s=-t$.  But then $\Ric(V)=0$ and $\Ric(E_i)=-2b^2$, so the metric is not quasi-Einstein.  In fact, we can see in this case that $V$ is a parallel field and then the metric is isometric to the product of the Heisenberg group and the real line, which has 3 constant Ricci eigenvalues $2b^2, 0,$ and $-2b^2$. 

Now assume that $s=t$.  Then we have $\Ric(E_1, E_1) = \Ric(E_2, E_2) = -2b^2$.  So the metric is quasi-Einstein if and only if 
\[ -2b^2 = \Ric(V,V) = -2r^2 -2s^2.\]
giving us that $r^2+s^2=b^2$.   This gives us that 
    \begin{eqnarray*}
        [V, E_1] &=& rE_1 + sE_2 \\{}
        [V, E_2] &=& sE_1 -rE_2 \\{}
        [E_1, E_2] &=& -2bK 
    \end{eqnarray*}
    Then $ad_V|_{\mathrm{span}\{E_1, E_2\}}$ is a symmetric matrix with zero trace and determinant $-b^2$, so by changing the basis $E_1, E_2$ so that is diagonalizes $ad_V$ we obtain a basis of the  Lie Algebra with non-zero Lie brackets 
    \begin{eqnarray*}
[E_1, E_2] = -2bK \qquad [V, E_1] = bE_1 \qquad [V, E_2] = -bE_2.
\end{eqnarray*}
and $\lambda=-2b^2$. Letting $b=c$, this is exactly the Lie algebra $Sol_1^4$ as described in Remark \ref{rem:4Dmetric}.

\section{$m$-quasi-Einstein metrics on $5$-dimensional unimodular Lie groups}
 
Now we analyze the 5-dimensional unimodular Lie groups that admit an $m$-quasi-Einstein metric where $K$ is Killing. The case where the Lie group is solvable has been resolved by the second author and Araujo in \cite{Araujo-Valiyakath}, so we will focus on the non-solvable cases. Again, let $\phi(\cdot) = \nabla_{\cdot} K$. Since   $K\in \ker(\phi)$ and the image of a skew-symmetric operator is even-dimensional, in dimension $5$ 
\[ \dim(\ker(\phi)) \in \{1,3,5\}. \]

When $\dim(\ker(\phi)) = 5,$ we have that $K$ is parallel and the metric locally splits as a product
\[ M = N^4 \times \mathbb{R}, \qquad g = g_N + dr^2, \]
where $(N^4, g_N)$ is a four-dimensional Riemannian manifold.   By \cite[Theorem 5]{Jensen}, a non-abelian, four-dimensional and Einstein Lie group must be solvable, but non-nilpotent. By \cite{DottiMiatello1982}, a non-flat unimodular solvable Lie group doesn't admit any Einstein metric. If $G$ is solvable, $G\times \bR$ is solvable as well. Hence there are no 5-dimensional non-flat unimodular Lie groups that admit a $m$-quasi-Einstein metric with  $\dim(\ker(\phi))=5.$
\medskip

 The next two lemmas describe the structure of  $5$-dimensional non-solvable Lie groups that comes from the Levi decomposition. 
 \begin{lemma}\label{lem levi}
Let $\fg$ be a unimodular non-solvable $5$-dimensional Lie algebra. Then $\fg=\fs\ltimes\bR^2,$ where $\fs\cong\mathfrak{su}(2)$ or $\mathfrak{sl}_2(\bR)$. 
\end{lemma}
\begin{proof}
By the Levi Decomposition Theorem, $\fg=\fs \ltimes \mathfrak{r},$ where $\mathfrak{r}=\operatorname{rad}(\fg)$ and $\fs$ is semisimple. Recall that $\operatorname{rad}(\fg)$ is the unique maximal solvable ideal of $\fg$.  The only semisimple Lie algebras of dimension at most $5$ have dimension $3$. Hence $\fs$ is either $\mathfrak{sl}_2(\bR)$ or $\mathfrak{su}(2),$ So, $\mathfrak{r}$ is a 2-dimensional Lie algebra. Hence it is either $\bR^2$ or $\mathfrak{aff}(1).$ However, since $\mathfrak{r}$ is an ideal, for any $x\in \mathfrak{r}$,  $\tr(\ad_x|_{\mathfrak{r}})= \tr(\ad_x)=0$, so $\mathfrak{r}$ must also be unimodular.  Since $\mathfrak{aff}(1)$ is not unimodular,  $\mathfrak{r}$ is $\bR^2.$
 \end{proof}

By Lemma~\ref{lem levi}, $\fg=\fs\ltimes\mathfrak r$ with $\mathfrak r=\operatorname{rad}(\fg)$ an ideal of
dimension $2$. Hence $\fs$ acts on $\mathfrak r$ by $\rho(x)=\operatorname{ad}_x|_{\mathfrak r}$,
a $2$-dimensional representation of $\fs$, this gives additional rigidity. 
\begin{lemma}\label{lemma rho}
Let $\rho\colon\mathfrak s \to \mathfrak{sl}_2(\bR)$, $\rho(x)=\operatorname{ad}_x|_{\mathfrak r}$. Then

\begin{enumerate}[(a)]
\item if $\mathfrak \fs\cong\mathfrak{su}(2)$, then $\rho=0$, so $\fg\cong\mathfrak{su}(2)\times\bR^2$;
\item if $\fs\cong\mathfrak{sl}_2(\bR):$ If  $\rho\neq0$, then $\rho$ is an isomorphism onto $\mathfrak{sl}_2(\bR)$. 
\end{enumerate}    
\end{lemma}
\begin{proof}

Since $\mathfrak{s}$ is a unimodular sub-algebra, $\tr(\ad_x|_{\fs})=0$ for all $x\in \fs.$ Then $0=\tr(\ad_x) =\tr(\ad_x|_{\fs})+ \tr(\rho(x)) = \tr(\rho(x))$.  So, $\rho(\mathfrak{s})\subset\mathfrak{sl}_2\bR$. As $\mathfrak{\fs}$ is simple, $\ker\rho$ is $0$ or $\mathfrak{s}$. If
$\rho\neq0$, then $\rho$ is injective, hence an isomorphism $\mathfrak{s}\cong\mathfrak{sl}_2\bR.$
This is impossible for $\mathfrak{\fs}=\mathfrak{su}(2).$ So, $\rho=0$ in that case.
\end{proof}

The next result shows how this structure coming from the Levi-decomposition restricts the structure of Killing fields on $5$-dimensional non-solvable Lie groups.  We note that this result only requires a left-invariant Killing field.  
\begin{proposition}\label{prop ker1}
If $(G,g)$ is a $5$-dimensional unimodular Riemannian Lie group that admits a left-invariant unit Killing field $K$ with $\dim(\ker\phi)=1$ then $G$ is solvable.
\end{proposition}

\begin{proof}
Suppose $G$ is non-solvable. First we prove that $\rho = 0$ case is not possible. From Lemma \ref{lem levi}, the Lie algebra of $G$ is $\fg=\fs\ltimes \bR^2.$ So, in the case when $\rho$ from Lemma \ref{lemma rho} is zero, $\fg$ is a direct product with one component $\bR^2$, hence has $\dim(Z(\fg))\geq 2.$ But $\operatorname{ad}_K$ is skew, $2g(\phi(X),Y)=-g([X,Y],K)$ for all $X,Y$. In particular, if $z\in Z(\fg)$ then $g(\phi(z),Y)=0$ for all $Y$, so $z\in\ker\phi=\bR K$. Hence
$Z(\fg)\subset\bR K$. This is a contradiction to $\dim(Z(\fg))\geq 2.$  So, we have  $\rho\neq 0.$ 

Hence, by Lemma \ref{lemma rho}, $\fg=\mathfrak{sl}_2(\bR)\ltimes \bR^2,$ and $\rho$ is injective. Now we will prove that $\rho\neq 0$ case is also not possible. For this, first we show that $K\notin\mathfrak r$. If $K\in\mathfrak r$,
then $\operatorname{ad}_K(\fg)\subset\mathfrak r$ and $\operatorname{ad}_K(\mathfrak r)=0$, so
$\operatorname{ad}_K^2=0$. Since $\operatorname{ad}_K$ is skew-symmetric,
$|\operatorname{ad}_KX|^2=-g(\operatorname{ad}_K^2X,X)=0$ for all $X$, so $K$ is in the center of $\fg$. But since $\rho$ is an isomorphism, $\fg$ has trivial center, which is a contradiction.

Next we prove that $\ad_K (\mathfrak r)=\mathfrak r.$ Let $K=s+v$ with $s\in\fs$ and $v\in\mathfrak r$. Since $K\notin\mathfrak r$, $s\neq0$, also since $\fr$ is Abelian, $[v,\fr]=0,$ so
$\operatorname{ad}_K|_{\mathfrak r}=\rho(s)\neq0$. Since $\mathfrak r$ is an ideal and
$\operatorname{ad}_K$ is skew-symmetric, $\operatorname{ad}_K|_{\mathfrak r}$ is a nonzero skew-symmetric operator on the $2$-dimensional space $\mathfrak r$, hence invertible, hence an isomorphism of $\mathfrak r$. So, $\ad_K (\mathfrak r)=\fr.$ 

Since $\ad_K$ is skew-symmetric, $g([x,K],K)=-g(x,[K,K])=0,$ hence $K\perp \ad_K(\fr)=\fr.$ So, let $x\in\fr,$ then for any $y\in\fg,$ by Koszul formula,
\[g(\phi(x),y)= -\frac{1}{2} g([x,y],K).\]
But $\fr$ is an ideal, so $[x,y]\in\fr.$ Since $K\perp \fr,$ we get that $\phi(x)=0$ for all $x\in\fr$ and $\fr \subset \ker(\phi)$.  But $\dim(\fr)=2$ and $\dim(\ker(\phi))=1,$ which is a contradiction.
\end{proof}

\subsection{ When $\dim(\ker(\phi)) = 3$}

In this section we wish to prove Theorem \ref{Thm:5DNonSolvable} from the introduction.  From the arguments above, if we have a non-solvable $m$-quasi Einstein metric on a $5$-dimensional Lie group then $\dim(\ker(\phi)) = 3$.  So there is a left-invariant orthonormal basis of vector fields $\{K, V_1, V_2, E_1, E_2\}$ such that
\[ \phi(K) = \phi(V_1) = \phi(V_2) = 0, \qquad \phi(E_1) = bE_2, \qquad \phi(E_2) = -bE_1 \] 
for some $b \neq 0$. Hence, $\ker(\phi) = \mathrm{span}\{K, V_1, V_2\}.$ We are then in the situation where we can apply Proposition \ref{Prop:Killing Calc}. Before doing so, we also consider the analogue of Lemma \ref{Lem:EigenRic} in this case:

   



\begin{lemma}\label{lem:Ricci5}Let $M$ be a complete Riemannian $5$-manifold admitting a unit Killing field $K$ with $\phi(\cdot) = \nabla_{\cdot} K$ and $\dim(\ker(\phi))=3$ at all points.  Let $p\in M$ and let $\{K, V_1,V_2, E_1, E_2\}$ be an orthonormal basis valid in neighborhood of $T_pM$ that diagonalizes $\phi$ over $\mathbb{C}$ so that
\[ \nabla_K K = \nabla_{V_i} K =  0 \quad \nabla_{E_1} K = bE_2 \quad \nabla_{E_2} K = -bE_1,\]
where $b\neq 0$ is constant.  Then $K$ is an eigenvector of the Ricci tensor if and only if 
\begin{enumerate}[(a)]
    \item $[E_1, E_2] \perp V_i$ for $i = 1,2$, and
    \item $g([V_1,E_j],V_1) + g([V_2,E_j],V_2) = 0$ for $j = 1,2.$
\end{enumerate}
\end{lemma}

\begin{proof}
From \eqref{eq KillingCurvature}, $R(K,U)V = -(\nabla_U\phi)(V) = -\nabla_U(\phi(V)) + \phi(\nabla_U V)$, we compute each term in
\[ \mathrm{Ric}(K) = R(K,V_1)V_1 + R(K,V_2)V_2 + R(K,E_1)E_1 + R(K,E_2)E_2. \]
Since $\phi(V_i) = 0$:
\[ R(K,V_i)V_i = \phi(\nabla_{V_i}V_i). \]
For the $E_i$ terms, as in the four-dimensional case:
\[ R(K,E_1)E_1 = -b\nabla_{E_1}E_2 + \phi(\nabla_{E_1}E_1), \qquad R(K,E_2)E_2 = b\nabla_{E_2}E_1 + \phi(\nabla_{E_2}E_2). \]
Summing:
\[ \mathrm{Ric}(K) = -b[E_1,E_2] + \phi\!\left(\nabla_{V_1}V_1 + \nabla_{V_2}V_2 + \nabla_{E_1}E_1 + \nabla_{E_2}E_2\right). \]
Now we check $\mathrm{Ric}(K,U) = 0$ for each $U \perp K$.

\medskip
\noindent\textit{$U = V_i$:} Since $\phi$ is skew-symmetric and $\phi(V_i) = 0$:
\[ \mathrm{Ric}(K,V_i) = -bg([E_1,E_2],V_i) + g\!\left(\phi(\cdots),V_i\right) = -bg([E_1,E_2],V_i). \]
Since $b \neq 0$, this vanishes if and only if $[E_1,E_2] \perp V_i$.

\medskip
\noindent\textit{$U = E_2$:} Since $\phi(E_2) = -bE_1$:
\begin{eqnarray*}
\mathrm{Ric}(K,E_2) &=& -bg([E_1,E_2],E_2) 
+ bg\!\left(\nabla_{V_1}V_1 + \nabla_{V_2}V_2 
+ \nabla_{E_1}E_1 + \nabla_{E_2}E_2,\, E_1\right).
\end{eqnarray*}
For the $[E_1,E_2]$ term, using $g(\nabla_{E_1}E_2,E_2) 
= \frac{1}{2}D_{E_1}g(E_2,E_2) = 0$:
\[ -bg([E_1,E_2],E_2) = -bg(\nabla_{E_1}E_2,E_2) 
+ bg(\nabla_{E_2}E_1,E_2) = bg(\nabla_{E_2}E_1,E_2). \]
The $\nabla_{E_i}E_i$ terms contribute $bg(\nabla_{E_2}E_2,E_1)$,
and $bg(\nabla_{E_2}E_1,E_2) + bg(\nabla_{E_2}E_2,E_1) 
= bD_{E_2}g(E_1,E_2) = 0$.
Hence:
\begin{equation}\label{eqn N46}
\mathrm{Ric}(K,E_2) = 0 \iff g(\nabla_{V_1}V_1 + \nabla_{V_2}V_2,\, E_1) = 0.     
\end{equation}
Similarly, plugging in $U=E_1$ gives
\begin{equation}\label{eqn N47}
 \mathrm{Ric}(K,E_1) = 0 \iff g(\nabla_{V_1}V_1 + \nabla_{V_2}V_2,\, E_2) = 0. \   
\end{equation}
Koszul formula applied to a left-invariant metric:
\[ g(\nabla_{V_i}V_i, U) = -g([V_i, U], V_i), \]
so \eqref{eqn N46} and \eqref{eqn N47} become
\[ g(\nabla_{V_1}V_1 + \nabla_{V_2}V_2, E_j) 
= -g([V_1,E_j],V_1) -g([V_2,E_j],V_2) = 0, \]
i.e.
\[ g([V_1,E_j],V_1) + g([V_2,E_j],V_2) = 0. \]
\end{proof}

\begin{proposition} \label{Prop:Uni5}
Let $(G,g)$ be a left-invariant metric on a  $5$-dimensional unimodular Lie group that admits a left-invariant Killing field $K$ that is an eigenvector of the Ricci tensor with $b\neq 0$ as in Lemma \ref{lem:Ricci5}. Then there is a left-invariant basis of vector fields  $\{K, V_1, V_2, E_1, E_2\}$ that diagonalizes $\phi$ such that
\begin{equation}\label{eq:lie-brackets}
\begin{aligned}
\relax [K,V_1] &= cV_2, \qquad [K,V_2] = -cV_1 \\[4pt]
[K,E_1] &= dE_2, \qquad [K,E_2] = -dE_1 \\[4pt]
[V_1,V_2] &= 0 \\[4pt]
[V_1,E_1] &= a_1V_1 + b_1V_2 + c_1E_1 + d_1E_2 \\[4pt]
[V_1,E_2] &= a_2V_1 + b_2V_2 + c_2E_1 - c_1E_2 \\[4pt]
[V_2,E_1] &= a_3V_1 - a_1V_2 + c_3E_1 + d_3E_2 \\[4pt]
[V_2,E_2] &= a_4V_1 - a_2V_2 + c_4E_1 - c_3E_2 \\[4pt]
[E_1,E_2] &= -2bK
\end{aligned}
\end{equation}  
for some constants $b, c, d, a_i, b_i, c_i, d_i$.
\end{proposition}

\begin{proof}

The brackets involving $K$ are determined in Proposition \ref{Prop:Killing Calc}. 
Also, by  Proposition~\ref{Prop:Killing Calc}, we have
\begin{equation}\label{eqn N45}
  [V_i,V_j] \perp E_1, E_2, K.
\end{equation}
Moreover, Proposition~\ref{Prop:Killing Calc}~5) gives
\begin{equation}\label{eqn N43}
  g([V_i,E_1],E_1) = -g([V_i,E_2],E_2).
\end{equation}
Since $\fg$ is unimodular, for $i \neq j$ we have
\[
  0 = \tr(\ad_{V_i}) = g([V_i,V_j],V_j) + g([V_i,E_1],E_1) + g([V_i,E_2],E_2),
\]
and hence \eqref{eqn N43} implies $g([V_i,V_j],V_j) = 0$. Together with
\eqref{eqn N45} this gives $[V_1,V_2] = 0$.

Lemma~\ref{lem:Ricci5} gives $[E_i,E_j] \perp V_1, V_2$, and
Lemma \ref{lem:Ricci5} b) implies
\begin{equation}\label{eqn N44}
  g([V_1,E_i],V_1) = -g([V_2,E_i],V_2).
\end{equation}
Since $\fg$ is unimodular, for $i \neq j$ we have
\[
  0 = \tr(\ad_{E_i}) = g([E_i,E_j],E_j) + g([E_i,V_1],V_1) + g([E_i,V_2],V_2),
\]
so \eqref{eqn N44} implies $g([E_i,E_j],E_j) = 0$. Combining this with
Proposition~\ref{Prop:Killing Calc}~1), we obtain $[E_1,E_2] = -2bK$.

The brackets $[V_j, E_i]$ are of the form given in (\ref{eq:lie-brackets}) because by Proposition \ref{Prop:Killing Calc}~5)
\[ g([V_j, E_1], E_1)=- g([V_j, E_2,] E_2),\]
and by Lemma \ref{lem:Ricci5}
\[ g([V_1, E_j], V_1)=- g([V_2, E_j], V_2).\]
\end{proof}

\begin{remark}\label{rmk n2}
From Proposition \ref{Prop:Uni5} we can see that $\fg'=\operatorname{span}\{K,E_1,E_2\}$ is a sub-algebra of $\fg$, and
\[
\mathfrak{g}' \cong
\begin{cases}
\mathfrak{su}(2), & bd<0, \\
\mathfrak{sl}(2,\mathbb{R}), & bd>0, \\
\mathfrak{h}_3, & d=0.
\end{cases}
\]
Hence $\fg= \fg' \oplus \bR^2.$ This is a vector space decomposition, $\mathbb{R}^2$ is also subalgebra since $[V_1, V_2]=0$ and is  the orthogonal complement of $\fg'$. 
\end{remark}

Now we consider the case where $\fg$ is not solvable.  Then, by Lemma \ref{lem levi}, $\fg=\fs \ltimes \fr$ where $\mathfrak{s}\cong\mathfrak{sl}_2(\mathbb{R})$ or $\mathfrak{su}(2)$, and $\fr$ is $2$-dimensional and abelian.  In the next two lemmas we understand how Levi decomposition interacts with the orthogonal vector space decomposition $\fg = \fg' \oplus \bR^2. $ 
\begin{lemma}
Let $\fg$ be as in Proposition \ref{Prop:Uni5}. If $\fg$ is not solvable then $d\neq0$ and hence $\fg' \cong \mathfrak{sl}_2(\mathbb{R})$ or $\mathfrak{su}(2)$.    
\end{lemma}
\begin{proof}
Suppose, for contradiction, that $d=0$ and $\fg$ is not solvable.  We have that $\fg= \fh_3\oplus \bR^2.$ 
Let $\pi\colon\mathfrak{g}\to\mathfrak{g}/\mathfrak{r}\cong\mathfrak{s}$ be the canonical projection map. Since $\mathfrak{r}$ is an ideal, the projection is a Lie algebra homomorphism. So, $\pi(\mathfrak{h_3})$ is a nilpotent subalgebra of $\mathfrak{s}$. Every nilpotent
subalgebra of $\mathfrak{sl}_2(\mathbb{R})$ or $\mathfrak{su}(2)$ has dimension at most $1$,
hence
\[
\dim(\mathfrak{h_3}\cap\mathfrak{r})=\dim\ker(\pi|_{\mathfrak{h}_3})= 2 .
\]
But $\dim\mathfrak{r}=2$, hence
$\mathfrak{r}\subset\mathfrak{h}_3$. Then $\bbR^2 \cap \mathfrak{r}=0$, so $\pi(\bbR^2)\subset \fs$ is $2$-dimensional.  But neither  $\mathfrak{sl}_2(\mathbb{R})$ nor $\mathfrak{su}(2)$ contains a 2-dimensional Abelian subalgebra, so this is a contradiction.

\end{proof}

\begin{lemma}\label{lem:rad-perp-E}
Let $\fg$ be as in Proposition \ref{Prop:Uni5}. If $\fg$ is not solvable and $d\neq0$ then $\mathfrak r \perp \mathrm{span}\{E_1, E_2\}.$
\end{lemma}
\begin{proof}
Let $x\in\mathfrak r$ and set $x_j=g(x,E_j)$. 
Writing $x=g(x,K)K+\sum_i g(x,V_i)V_i+\sum_j x_jE_j$ and using
$\phi(K)=\phi(V_1)=\phi(V_2)=0$, $\phi(E_1)=bE_2$, $\phi(E_2)=-bE_1$, we get
\[\phi(x)=x_1\phi(E_1)+x_2\phi(E_2)=b(x_1E_2-x_2E_1).\]

We have that \[[K,x]=\sum_i g(x,V_i)[K,V_i]+x_1[K,E_1]+x_2[K,E_2].\] Since $[K,V_i]\in\operatorname{span}\{V_1,V_2\}\perp E_1,E_2$, and
$[K,E_1]=dE_2$, $[K,E_2]=-dE_1,$
\[
g([K,x],E_1)=-dx_2,\qquad g([K,x],E_2)=dx_1 .
\]
Hence $g(\phi(x),[K,x])=bd\,(x_1^2+x_2^2)$. On the other hand, $[K,x]\in\mathfrak r$ because $\mathfrak r$
is an ideal, so $[x,[K,x]]=0$ because $\mathfrak r$ is Abelian. By Koszul formula,
$2g(\phi(X),Y)=-g([X,Y],K)$ with $X=x$, $Y=[K,x]$ then gives $g(\phi(x),[K,x])=0$. Since $bd\neq0$,
we conclude $x_1=x_2=0$.
\end{proof}
\begin{lemma}
Let $\fg$ be as in Proposition \ref{Prop:Uni5}. If $\fg$ is not solvable and $d\neq0$ then $\fg$ has brackets given by 
\begin{equation}\label{eq:lie-brackets2}
\begin{aligned}
\relax [K,V_1] &= cV_2, \qquad [K,V_2] = -cV_1 \\[4pt]
[K,E_1] &= dE_2, \qquad [K,E_2] = -dE_1 \\[4pt]
[V_1,V_2] &= 0 \\[4pt]
[V_1,E_1] &= a_1V_1 + b_1V_2 -\mu_1dE_2 \\[4pt]
[V_1,E_2] &= a_2V_1 + b_2V_2 + \mu_1dE_1 \\[4pt]
[V_2,E_1] &= a_3V_1 - a_1V_2  -\mu_2 dE_2 \\[4pt]
[V_2,E_2] &= a_4V_1 - a_2V_2 + \mu_2 dE_1 \\[4pt]
[E_1,E_2] &= -2bK
\end{aligned}
\end{equation}
for some constants $b\neq 0, c, d\neq 0, a_i, b_i, \mu_i.$
\end{lemma}
\begin{proof}
In terms of (\ref{eq:lie-brackets}) we wish to show that $c_1=c_3=0$, $c_2=-d_1=\mu_1d$ and $c_4=-d_3=\mu_2d$. We first prove that $K\notin \mathfrak r.$ Suppose $K\in\mathfrak r$. Since $\mathfrak r$ is an ideal, $dE_2=[K,E_1]\in\mathfrak r$. But
$\mathfrak r\perp E_2$ by Lemma~\ref{lem:rad-perp-E}, so $dE_2=0$, contradicting $d\neq0$.\\

Next we find a basis of $\mathfrak r$ in terms of $V_i$ and $K.$ Since $K\notin\mathfrak r$, we have $\mathfrak r\cap\bR K=0$, so
$\dim(\mathfrak r+\bR K)=\dim\mathfrak r+1=3$. As $\mathfrak r+\bR K\subset\operatorname{span}\{K,V_1,V_2\}$
and both have dimension $3$, we get $\mathfrak r+\bR K=\operatorname{span}\{K,V_1,V_2\}$. So,
$V_i\in\mathfrak r+\bR K$ for $i=1,2$, so there are $x_i\in\mathfrak r$ and $t_i\in\bR$ with
$V_i=x_i+t_iK$. Setting $\mu_i=-t_i$, we get
\[
V_i+\mu_iK=x_i\in\mathfrak r\qquad(i=1,2).
\]
The vectors $V_1+\mu_1K$ and $V_2+\mu_2K$ are linearly independent. As $\dim\mathfrak r=2$, it follows that
\[
\mathfrak r=\operatorname{span}\{V_1+\mu_1K,\;V_2+\mu_2K\}.
\]

Since $\mathfrak r$ is an ideal, $[V_i+\mu_iK,E_j]\in\mathfrak r$, and $\mathfrak r\perp E_1,E_2$.
Therefore, for all $i,j,k\in\{1,2\}$,
\[
0=g([V_i+\mu_iK,E_j],E_k)=g([V_i,E_j],E_k)+\mu_i\,g([K,E_j],E_k).
\]
Using $[K,E_1]=dE_2$ and $[K,E_2]=-dE_1$, this gives
\[
c_1=c_3=0,\qquad d_1=-\mu_1d,\quad c_2=\mu_1d,\qquad d_3=-\mu_2d,\quad c_4=\mu_2d,
\]
so $c_2=-d_1$ and $c_4=-d_3$.
\end{proof}
Now we can use the Jacobi identity to break the analysis into two cases,  $c=0$ and $c\neq 0$.

\begin{lemma}\label{lem:jacobi-all}
Let $\fg$ be as in Proposition \ref{Prop:Uni5}. If $\fg$ is not solvable and $b,d\neq0$ then either 
\begin{enumerate}[(a)]
\item $c=0$, and the non-zero Lie brackets in the basis $\{K, V_1, V_2, E_1, E_2\}$ are
\begin{equation}\label{eq:lie-bracketsc0}
\begin{aligned}
\relax [K,E_1] &=  dE_2, \qquad &[K,E_2] &= -dE_1 \\[4pt]
[V_1,E_1] &=  -\mu_1dE_2 \qquad &[V_1,E_2] &=   \mu_1dE_1 \\[4pt]
[V_2,E_1] &=   -\mu_2 dE_2\qquad & [V_2,E_2] &= \mu_2 dE_1  \\[4pt]
[E_1,E_2] &= -2bK
\end{aligned}
\end{equation}
In particular, the vectors $V_i+\mu_iK$ are central, and $\fg\cong\fg'\times\bR^2$, or

\item $c\neq0$, and the non-zero Lie brackets in the basis $\{K, V_1, V_2, E_1, E_2\}$ are
\begin{equation}\label{eq:lie-bracketsc!0}
\begin{aligned}
\relax [K,V_1] &= cV_2, \qquad &[K,V_2] &= -cV_1\\[4pt]
[K,E_1] &= \pm 2cE_2, \qquad &[K,E_2] &= \mp2cE_1 \\[4pt]
[V_1,E_1] &= a_1V_1 + b_1V_2 \\[4pt]
[V_1,E_2] &= a_2V_1 + b_2V_2  \\[4pt]
[V_2,E_1] &= b_1V_1 - a_1V_2  \\[4pt]
[V_2,E_2] &= b_2V_1 - a_2V_2  \\[4pt]
[E_1,E_2] &= -2bK
\end{aligned}
\end{equation}
Moreover, $bd=2(a_2^2+b_2^2)>0$. In particular $\fg'\cong\mathfrak{sl}_2(\bR)$ and $\fg\cong\mathfrak{sl}_2(\bR)\ltimes\bR^2.$

\end{enumerate}
\end{lemma}
\begin{proof}

The Jacobi identity for $(K,V_i,E_j)$, after comparing coefficients, gives 
\begin{equation}\label{eqn N79}
 c\mu_1=c\mu_2=0, \qquad a_3=b_1, a_4=b_2,   
\end{equation} 
\begin{equation}\label{eqn N78}
2ca_1=db_2,\qquad 2cb_2=da_1,\qquad 2cb_1=-da_2,\qquad 2ca_2=-db_1 .    
\end{equation}

The Jacobi identity for $(V_1,E_1,E_2)$, using $[V_1,[E_1,E_2]]=2b[K,V_1]=2bcV_2$ and comparing
$V_2$-components, gives 
\begin{equation}
a_1b_2-a_2b_1=bc.    
\end{equation}
(a) If $c=0$, \eqref{eqn N78} gives $da_1=da_2=db_1=db_2=0$, so all $a_k,b_k$ vanish.
Then $[V_i+\mu_iK,E_j]=0$ by the bracket relations, and $[V_i+\mu_iK,K]=0=[V_1+\mu_1K,V_2+\mu_2K]$.
So $V_i+\mu_iK$ is central, and $\fg=\fg'\oplus\operatorname{span}\{V_1+\mu_1K,V_2+\mu_2K\}$ is a direct product of ideals, hence $\fg = \fg' \times \bR^2$.

(b) If $c\neq0$, then \eqref{eqn N79} gives that $\mu_1=\mu_2=0$. Since $bc\neq0$, $a_k,b_k$ doesn't vanish, and \eqref{eqn N78} force $d^2=4c^2$. Write $d=2\varepsilon c$ with $\varepsilon=\pm1$; then
$a_1=\varepsilon b_2$ and $b_1=-\varepsilon a_2$. Hence $bc=a_1b_2-a_2b_1=\varepsilon(a_2^2+b_2^2)$, and
\[
bd=2\varepsilon bc=2(a_2^2+b_2^2)>0 .
\]
So, by Remark~\ref{rmk n2}, $\fg'\cong\mathfrak{sl}_2(\bR)$. Since $\mu_i=0$, $\operatorname{span}\{V_1,V_2\}$ is
an ideal, and $\operatorname{ad}_K$ acts on it nontrivially because $c\neq0$.
\end{proof}

Now we are ready to prove Theorem \ref{Thm:5DNonSolvable}. 
\begin{proof}[Proof of Theorem \ref{Thm:5DNonSolvable}]
We suppose that $(G,g)$ is a left-invariant metric on a  $5$-dimensional simply connected unimodular non-solvable Lie group.  From Jensen, we know that $\dim(\ker(\phi)) \neq 5$ and by Proposition \ref{prop ker1} that $\dim(\ker(\phi)) \neq 1$, so $\dim(\ker(\phi)) =3$.  We can then apply Lemma \ref{lem:jacobi-all} and we have the two cases given by (\ref{eq:lie-bracketsc0}) and (\ref{eq:lie-bracketsc!0}). 

In the first case, when $c=0$ applying Koszul's formula gives us that $V_1$ and $V_2$ are parallel fields with respect to our metric.  Then since the Lie group is simply connected, we have that $(G,g)$ is isometric to a product metric on $SU(2)\times \bbR ^2 $.  But, since $\Ric(V_i)=0$, $\lambda =0$ and the metric on $SU(2)$ must also be quasi-Einstein.  Proposition \ref{Prop:3D mqe metrics} then determines the metric on $SU(2).$

To finish the proof we want to show there is no quasi-Einstein metric in the $c\neq 0$ case.  We can do this by computing the Ricci tensor directly. The Koszul formula applied to the Lie brackets (\ref{eq:lie-bracketsc!0}) gives
\begin{align*}
&\nabla_KE_2=-(b+d)E_1,\qquad \nabla_{E_1}K=bE_2,\qquad \nabla_{E_2}K=-bE_1,\qquad \nabla_{V_i}K=0,\\
&\nabla_{E_1}E_2=-bK,\qquad \nabla_{E_1}E_1=\nabla_{E_2}E_2=0,\qquad \nabla_{E_j}V_i=0,\qquad
 \nabla_{V_i}E_j=[V_i,E_j],\\
&\nabla_{V_1}V_1=-a_1E_1-a_2E_2,\qquad \nabla_{V_1}V_2=\nabla_{V_2}V_1=-b_1E_1-b_2E_2,\qquad
 \nabla_{V_2}V_2=a_1E_1+a_2E_2 .
\end{align*}

To compute $\operatorname{Ric}(V_1,V_1)$ and $\operatorname{Ric}(V_2,V_2),$ since $\nabla_{E_j}V_i=0$ and $\nabla_{E_j}E_j=0$, we get
\[R(V_i,E_j)E_j=-\nabla_{E_j}[V_i,E_j]-\nabla_{[V_i,E_j]}E_j =-\nabla_{[V_i,E_j]}E_j =-\big[[V_i,E_j],E_j\big].\] Hence
\begin{align*}
R(V_1,E_1)E_1&=-(a_1^2+b_1^2)V_1,\qquad R(V_1,E_2)E_2=-(a_2^2+b_2^2)V_1,\\
R(V_2,E_1)E_1&=-(a_1^2+b_1^2)V_2,\qquad R(V_2,E_2)E_2=-(a_2^2+b_2^2)V_2 .
\end{align*}
Moreover,
\begin{align*}
R(V_1,V_2)V_2&=\nabla_{V_1}\nabla_{V_2}V_2-\nabla_{V_2}\nabla_{V_1}V_2
 =a_1[V_1,E_1]+a_2[V_1,E_2]+b_1[V_2,E_1]+b_2[V_2,E_2],\\
R(V_2,V_1)V_1&=\nabla_{V_2}\nabla_{V_1}V_1-\nabla_{V_1}\nabla_{V_2}V_1
 =-a_1[V_2,E_1]-a_2[V_2,E_2]+b_1[V_1,E_1]+b_2[V_1,E_2],
\end{align*}
so $g(R(V_1,V_2)V_2,V_1)=g(R(V_2,V_1)V_1,V_2)=a_1^2+a_2^2+b_1^2+b_2^2$. Therefore
\[
\operatorname{Ric}(V_1,V_1)=\operatorname{Ric}(V_2,V_2)
=(a_1^2+a_2^2+b_1^2+b_2^2)-(a_1^2+b_1^2)-(a_2^2+b_2^2)=0,
\]
and hence, if we had a quasi-Einstein metric in this case, then  $\lambda=0$. On the other hand, to compute $\operatorname{Ric}(E_1,E_1),$
\begin{align*}
R(E_1,E_2)E_2&=-\nabla_{E_2}\nabla_{E_1}E_2-\nabla_{[E_1,E_2]}E_2
 =b\,\nabla_{E_2}K+2b\,\nabla_KE_2=-(3b^2+2bd)E_1,\\
g(R(E_1,V_i)V_i,E_1)&=g(R(V_i,E_1)E_1,V_i)=-(a_1^2+b_1^2)
\qquad(i=1,2).
\end{align*}
Hence
\[
\operatorname{Ric}(E_1,E_1)=-2b^2-2bd-2(a_1^2+b_1^2).
\]
But this can never be zero since, by Lemma \ref{lem:jacobi-all}, $bd>0$. Therefore, there is no quasi-Einstein metric in this case. 
\end{proof}

\section{Constructing quasi-Einstein Metrics as Circle Bundles}

In this section, we will construct a family of quasi-Einstein metrics $(M,g,X)$ with a constant length Killing field $X$ as principal circle bundles over $S^2 \times S^2$.  This will produce homogeneous examples that are five dimensional, simply connected, non-Sasakian and not a Lie group.  This provides additional examples to the simply connected  four and five dimensional examples given in the previous section, which are all left invariant metrics on Lie groups. 

For a more complete background on the topology of smooth circle bundles and Riemannian submersion with totally geodesic fibers, see \cite[Chapter 6]{Morita} and \cite[Chapter 9]{Besse87}.  A (smooth) circle bundle is a map $\pi:M \to B$ such that, for each $b\in B$, there is an open neighborhood $U$ and a diffeomorphism $\phi: \pi^{-1}(U) \to U \times S^1$ such that, for each $u\in \pi^{-1}(U)$, $\pi(u)= \pi_1 \circ \phi(u)$ where $\pi_1: U \times S^1 \to U$ is the projection.  An $S^1$ bundle admits the structure of a principal bundle if and only if it is orientable and a principal bundle always admits a free $S^1$-action where $\pi$ is the quotient map and $B = M/S^1$.  Principal $S^1$-bundles are classified by their Euler (or Chern) class, which is an element of $H^2(B, \mathbb{Z})$. 

Let $\theta_0$ be a left-invariant $1$-form on $S^1$ such that $\int_{S^1} \theta_0 = 2\pi$.  Given a principal circle bundle, $\pi:M \to B$,  a connection $1$-form, $\eta$ is a $1$-form that pulls back to $\theta_0$ when identified with $\pi^{-1}(p)$ and is invariant under the $S^1$-action. Given a principal circle bundle $\pi:M \to B$ a connection $1$-form always exists.  Moreover, given a  connection $1$-form and a Riemannian metric, $g_B$ on $B$, there is a unique Riemannian metric $g$ on $M$ such that $\pi:(M,g) \to (B, g_B)$ is a Riemannian submersion with totally geodesic fibers and such that the horizontal space of the submersion is the kernel of $\eta$.  Then, a unit length vertical vector field is a Killing field for the metric with totally geodesic fibers of length $2\pi$. The curvature $2$-form of the connection is $d\eta$.  There is a unique closed $2$-form, $\Omega$, defined on $B$ which satisfies $d\eta = \pi^*\Omega$. In the case where $B$ is compact (as will be the case for us), we may choose $\eta$ in such a way that $\Omega$ is the harmonic representative of its cohomology class $[\Omega] \in H^2(B, \mathbb{R})$. Throughout this section, we make this choice.  It turns out that, up to a multiple of $2\pi$, $\Omega$ is the Euler class of the bundle.

Putting this abstract framework together, we can see that for each choice of base metric $(B, g_B)$ and integral cohomology class $\alpha \in H^2(B, \mathbb{Z})$ we obtain a total space that is a circle bundle over $B$ that admits a constant length Killing field. In our case we will let $B = S^2 \times S^2$, then $H^2(B, \mathbb{Z})= \mathbb{Z} \oplus \mathbb{Z}$.  Let $(p,q) \in H^2(B, \mathbb{Z})$ where $pq > 0$ and let $M_{p,q}$ be the principal circle bundle with Euler class $(p, q)$. To fix a metric we will take a principal connection and a product base metric $g_B = a^{-1} g_{S^2} + b^{-1} g_{S^2}$, $a,b>0$. Note that $a$ and $b$ are the Gauss curvature of respective factors. Then we obtain a Riemannian manifold, which we will denote as $(M_{p,q}, g_{a,b})$ that admits a constant length Killing field.  The following lemma determines when $(M_{p,q}, g_{a,b})$ is $m$-quasi Einstein. 

\begin{lemma} \label{lem:circ_bund}
$(M_{p,q}, g_{a,b}, X)$ is quasi-Einstein with $X$ a constant length vertical Killing field  if and only if 
        \begin{align} \label{eq:cond_1}
         &a\left ( ap^2 - 8 \right )- b\left ( bq^2 - 8 \right ) = 0.
        \end{align}
     Furthermore,
        \[  \mu := \frac{p^2a^2}{8}+\frac{q^2b^2}{8}\]
    \noindent is the vertical Ricci eigenvalue, the quasi-Einstein constant,  $\lambda$,  is 
        \begin{align} \label{eqn:RicciHoriz}
            \lambda = a - \frac{p^2a^2}{8} = b-\frac{q^2b^2}{8},
        \end{align}  and 
        \[ \frac{|X|^2}{m} =  \mu - \lambda.  \]
\end{lemma}

\begin{proof}
    Let $\eta_{p,q}$ be the connection form associated to the principal circle bundle over $B$ represented by the element $(p,q) \in H^2(B, \mathbb{Z})$ (where again $pq > 0$), and let $\eta_1$ and $\eta_2$ be the generators of $H^2(B, \mathbb{Z})$.  We have that

        \[ d\eta_{p, q} = \pi^*\Omega \qquad \Omega = 2\pi \left(p[\eta_1] + q[\eta_2]\right). \]

    Note that $\eta_1$ and $\eta_2$ integrate to $1$ over the first and second sphere factors in the product respectively. Then, by \cite[Proposition 3.8]{Cochran} we have that the manifold is quasi-Einstein if and only if $\Omega$ is closed, co-closed and 
    \begin{eqnarray} \Ric_B(Y,Z) = \frac 12 g(\Omega_Y, \Omega_Z) + \left( \frac{|\Omega|^2}{4} -\frac{|X|^2}{m}\right) g_B(Y, Z)  \label{eqn:S1QE} \end{eqnarray}
    where $g(\Omega_Y, \Omega_Z) = \sum_i \Omega(Y, E_i)\Omega(Z, E_i) $ where $\{E_i\}$ is an orthonormal basis of $(B, g_B). $ 

   Note that in our case,  $\Omega$ is harmonic, thus closed and co-closed.  To compute (\ref{eqn:S1QE}) let $vol_1$ and $vol_2$ be the volume forms of the the first and second sphere factor respectively.   As $\Omega$ is $SO(3) \times SO(3)$ invariant, there are constants, $f_1, f_2$ such that 
   \[ \Omega =  2\pi \left(p[\eta_1] + q[\eta_2]\right) = f_1 vol_1 + f_2 vol_2. \]
   Integrating over the first factor gives $2\pi p = \frac{4\pi}{a} f_1$, so $f_1 = \frac{pa}{2}$. Similarly, $f_2 = \frac{qb}{2}$.
    
    Now let $E_1, E_2$ be an orthonormal frame in a neighborhood of a point on the first $S^2$ factor (of curvature $a$) and $E_3, E_4$ an orthonormal frame in a neighborhood of a point on the second $S^2$ factor (of curvature $b$).    Then $vol_1 = E^1 \wedge E^2 $ and $vol_2 = E^3 \wedge E^4 $ where $E^i$ is the dual basis of $1$-forms for the basis of vector fields $E_i$.  Then in this frame we have $f_1 = \Omega(E_1, E_2) = - \Omega(E_2, E_1)$ and $f_2 = \Omega(E_3, E_4) = -\Omega(E_4, E_3)$ and all other components of $\Omega$ are  $0$. 

    Then we have 
    \begin{eqnarray*}
        |\Omega|^2 &=& 2f_1^2 + 2f_2^2 \\ 
        g(\Omega_{E_1}, \Omega_{E_1}) &=& f_1^2 = g(\Omega_{E_2}, \Omega_{E_2})\\
        g(\Omega_{E_3}, \Omega_{E_3}) &=& f_2^2 = g(\Omega_{E_4}, \Omega_{E_4})\\
        g(\Omega_{E_i}, \Omega_{E_j}) &=& 0 \qquad i\neq j
    \end{eqnarray*} 
    Plugging this into (\ref{eqn:S1QE}) we have that the metric is $m$-Quasi Einstein if and only if 
    \begin{eqnarray*}
        a &=&  f_1^2 + \frac{1}{2} f_2^2 - \frac{|X|^2}{m} \\
        b &=&  f_2^2 + \frac{1}{2} f_1^2 - \frac{|X|^2}{m}
    \end{eqnarray*}
    which implies 
    \[f_1^2 + \frac{1}{2} f_2^2 - a =  f_2^2 + \frac{1}{2} f_1^2 - b \]
    which, after plugging in $f_1 = \frac{pa}{2}$ and $f_2 = \frac{qb}{2}$ gives 
    \[ \frac{1}{4} p^2 a^2 + \frac{1}{8} q^2 b^2 -a = \frac{1}{4} q^2 b^2 + \frac{1}{8} p^2 a^2 - b, \]
    which is equivalent to (\ref{eq:cond_1}).  Once we have this condition, we can plug back into the formulae for the Ricci tensor and obtain
    \begin{eqnarray*}
    \mu &=& \Ric(K,K) = \frac{1}{4} |\Omega|^2 = \frac{p^2a^2}{8}+\frac{q^2b^2}{8}\\
    \lambda &=& \Ric(E_1, E_1) = \Ric(E_2, E_2) = \Ric_B(E_1, E_1) - \frac12 g(\Omega_{E_1}, \Omega_{E_1}) = a - \frac{p^2a^2}{8} \\
     \lambda &=& \Ric(E_3, E_3) = \Ric(E_4, E_4) = \Ric_B(E_3, E_3) - \frac12 g(\Omega_{E_3}, \Omega_{E_3}) = b - \frac{q^2b^2}{8} \\
    \end{eqnarray*}
    and we can see that (\ref{eq:cond_1}) is equivalent to the two expressions for $\lambda$ being equal.  

    Plugging this expression back into the expression for $|X|^2$ we obtain 
    \[ |X|^2 = m\left( \mu - \lambda\right) = m\left( \frac{1}{4} p^2 a^2 + \frac{1}{8} q^2 b^2 - a\right). \]
    This determines the sign of $m$, then once $m$ is chosen, determines $|X|^2$.  
   
\end{proof}

From the proof of Lemma \ref{lem:circ_bund} we can also see that Einstein metrics exist on these manifolds when $\mu=\lambda$.  These examples were first constructed in \cite{Wang-Ziller} and are also discussed in \cite{Alekseevsky96}.  If we solve  the equations $\lambda = a- \frac{p^2 a^2}{8} = b - \frac{q^2b^2}{8} $ for the quadratic terms and plug them into the expression for $\mu-\lambda$ we obtain
\[ \mu-\lambda = a + b - 3\lambda.    \]
This shows that the metric is Einstein if $a+b=3 \lambda$. Since $a,b>0$ this implies that $\lambda>0$ for the Einstein metrics (which is expected from the Bochner theorem).  Moreover, if $a+b < 3\lambda$ then $m<0$ and if $a+b> 3\lambda$ then $m>0$.

In the following proposition, we determine useful information about the topological and geometric structure of the total spaces of the principal circle bundles $M_{p,q}$ (again for $pq > 0$) constructed above.

\begin{proposition} \label{prop:Mpq}
    \begin{itemize}
        \item[(a)] $(M_{p,q}, g_{a,b})$ is homogeneous.
        \item[(b)] $M_{p,q} \cong S^2 \times S^3$ whenever $\mathrm{gcd}({|p|,|q|}) = 1$.
        \item[(c)] Let $(M_{p, q}, g_{a,b})$ be a quasi-Einstein with $X \neq 0$ a constant multiple of the vertical Killing field. Then $(M_{p, q}, g_{a,b})$ is homothetic to a Sasakian manifold if and only if $a=b$.
    \end{itemize}
\end{proposition}

\begin{proof}
    Beginning with part (a), let $G= SU(2) \times SU(2)$, and consider the torus bundle $G \to S^2 \times S^2$ which is the product of two Hopf fibrations. Let $\phi \colon T^2 \to S^1$ be given by $\phi_{p,q}(z_1, z_2) = z_1^pz_2^q$ for integers $p, q$, and let $H_{p,q} = \mathrm{ker}\phi_{p,q}$ Note that the torus bundle above descends to a principal circle bundle $G/H_{p,q} \to S^2 \times S^2$ given by $gH_{p,q} \mapsto gT^2$. Since circle bundles over $B$ are given uniquely by their Chern class, we can make the identification $M_{p,q} = G/H_{p,q}$. Since left multiplication on $G$ descends to a transitive, isometric group action on $G/H_{p,q} = M_{p,q}$, we conclude that $M_{p,q}$ is homogeneous as desired.

    For part (b), let $M_{p,q}$ be the total space of the class of examples above where we fix $p,q$ to be relatively prime integers. As above, $M_{p,q} = G/H$, where $H_{p,q}=\{(z^{q}, z^{-p}) | z \in S^1\}$. We can refer to \cite{Alekseevsky96} to now see that $M_{p,q} \cong S^3 \times S^2$, but we present a more complete argument here. $H$ is a connected circle on the torus, thus a closed Lie subgroup of $T^2$, and so we have a fibration $S^1 \to S^3 \times S^3 \to M_{p, q}$. We thus have a long exact sequence of homotopy groups:

        \begin{align}
            \cdots \rightarrow \pi_2(S^1) \to \pi_2(S^3 \times S^3) \to \pi_2(M_{p,q}) \to \pi_1(S^1) \to \pi_1(S^3 \times S^3) \to \pi_1(M_{p, q}) \to \cdots.
        \end{align}
    
    \noindent Since $\pi_2(S^3 \times S^3) = \pi_1(S^3 \times S^3) = 0$, the long exact sequence yields $\pi_2(M_{p,q}) \cong \mathbb{Z}$. When $p,q$ are coprime, $H_{p,q}$ is connected, and so $\pi_0(H_{p,q}) = 0$. We can therefore use the above exact sequence to also obtain $\pi_1(M_{p,q}) = 0$. Hence $M_{p,q}$ is simply connected. By Hurewicz's theorem, we can further conclude that $H_2(M_{p, q} ; \mathbb{Z}) \cong \pi_2(M_{p,q}) \cong \mathbb{Z}$. 

    Furthermore, $M_{p,q}$ is spin since its first and second Steifel-Whitney classes vanish. Hence, $M_{p,q}$ (when $p,q$ are coprime) is a simply connected, spin, 5-manifold with $H_2 \cong \mathbb{Z}$. By Theorem A of \cite{Smale62}, it follows that $M_{p,q} \cong S^3 \times S^2$. 

    Next, we prove (c). First, we show that if an example $M_{p,q}$ in the class above is homothetic to a Sasakian manifold, then $a = b$. First, we note that the Reeb vector field $\xi$ associated to the Sasakian manifold must lie in the vertical space of the circle bundle. To see why, we note that $X$ is a Ricci eigenvector, distinct from the Ricci eigenvalue on the horizontal space. Also, it is a standard fact that the endomorphism $\phi$ associated with the Sasakian structure commutes with the Ricci tensor.  Since $\phi$ is skew-symmetric, it vanishes on the vertical direction, and so the Reeb vector field is tangent to $\mathrm{ker} \phi$. Hence, $\xi$ must be vertical.

    Next, it is also a standard fact that if $(M, g, \phi, \xi)$ is Sasakian, then all sectional curvatures involving the Reeb field $\xi$ must be equal to 1. The sectional curvatures of a plane containing the vertical directions and a vector on a base sphere are:

    \[ \kappa_1 =  \frac{p^2a^2}{16} \qquad \kappa_2 =\frac{q^2b^2}{16}. \]

\noindent Combining this with (\ref{eqn:RicciHoriz}) implies that

    \[ \lambda = a - 2\kappa_1 = b-2\kappa_2 \]

    \noindent so if the metric is homothetic to a Sasakian manifold, $\kappa_1=\kappa_2$ which immediately gives $a=b$.

    For the converse, consider $a=b$ then from (\ref{eq:cond_1}) we have $|p|=|q| := k$. Choose a K\"ahler form on $S^2 \times S^2$: 

    \[ \omega = \mathrm{sgn}(p)\Omega_1 +\mathrm{sgn}(q)\Omega_2. \]

    We have $d\theta = \frac{ka}{2}\pi^*\omega$. 
    Thus, one can rescale the metric $g$ so that $d\theta$ is equal to the pullback of the K\"ahler form. This is the standard construction of a Sasakian manifold over a K\"ahler base.
    
\end{proof}

Finally, we observe that the construction outlined in Lemma \ref{lem:circ_bund} provides  the examples that imply Theorem \ref{thm:mqe_circ_bundle}.

\begin{proof}[Proof of Theorem \ref{thm:mqe_circ_bundle}]
     We characterize the solutions by parameterizing in terms of $\lambda$. Take $(p,q) \in \mathbb{Z}^2$.  Let $\lambda \in \mathbb{R}$. We have the two equations for $\lambda$, 
     \begin{align*}
         &\lambda = a - \frac{p^2a^2}{8} \\
         &\lambda = b - \frac{q^2b^2}{8}.
     \end{align*}
     Viewing these as quadratic equations for $a$ and $b$ respectively gives
        \begin{align}
            &a = \frac{4}{p^2} \left ( 1 \pm \sqrt{1-\frac{p^2\lambda}{2}} \right ) \label{eq:a}
            \\&b = \frac{4}{q^2} \left ( 1 \pm \sqrt{1-\frac{q^2\lambda}{2}} \right ). \label{eq:b}
        \end{align}
     If $\lambda \leq 0$, this uniquely determines $a,b$ and therefore yields a unique solution for each choice of $\lambda$, $|p|$ and $|q|$. If $0 < \lambda < 2/\mathrm{max}(p^2, q^2)$, then \eqref{eq:a} and \eqref{eq:b} both yield two positive roots for $a$ and $b$ respectively, yielding four possible pairs $(a,b)$ and hence for possible quasi-Einstein metrics. When $\lambda = 2/p^2$ or $\lambda = 2/q^2$, there is a repeated root and thus only two possible pairs $(a,b)$ (recall again we require $a,b > 0$). If $\lambda = 2/p^2 = 2/q^2$, then there is only one possible solution pair $(a,b)$. If $\lambda > 2/\mathrm{max}(p^2, q^2)$, then there are no solutions. Thus we have shown that for any $p, q$, there are values of $a, b$ which give quasi-Einstein metrics for $\lambda>0$, $\lambda =0$, and $\lambda < 0$. 

    For $p, q \neq 0$ such that $\gcd(|p|, |q|)=1$, by Proposition \ref{prop:Mpq}, the manifold $(M_{p,q}, g_{a,b})$ is a homogeneous metric on  $S^2 \times S^3$. So to justify the theorem we just have to show that these give infinitely many-non homothetic examples. First note that we have normalized the metrics such that the vertical fiber is length $2\pi$.  Restricting ourselves to the non-Einstein cases, we can also see that any homothety must preserve the vertical direction since it is a $1$-dimensional eigenspace of the Ricci tensor. Thus, since the length of the vertical fiber is fixed,  any homothety must be an isometry. Also note that from the argument in part (c) of Proposition \ref{prop:Mpq}, we have 
    \[ a = \lambda + 2\kappa_1 \qquad b=\lambda + 2 \kappa_2\]
    where $\kappa_1$ $\kappa_2$ are the sectional curvatures of planes that contain $X$.  Since $\lambda, \kappa_1, \kappa_2$ are isometry invariants, this shows that $a$ and $b$ are also isometry invariants for the quasi-Einstein metrics.  

    Furthermore, (\ref{eq:a}) and (\ref{eq:b}) show that $a$ and $b$ are just determined by $|p|$ and $|q|$. Thus if $\{|p_1|, |q_1|\} \neq \{|p_2|, |q_2|\}$, then corresponding metrics with quasi-Einstein constant $\lambda$ will not be isometric, giving infinitely many non-homothetic examples. 

    Note that, in fact, for a fixed $\lambda 
    \leq 0$, there is a quasi-Einstein metric for each choice of $p$ and $q$. So there are infinitely many non-homothetic metrics for each choice of $\lambda \leq 0$. For $\lambda >0$ the restriction that $\lambda < \frac{2}{\max\{p^2, q^2\}}$ implies $p^2,q^2 \leq  \frac{2}{\lambda}$. Since $p,q$ are integers, this shows that there are examples with this normalization if and only if $\lambda \leq 2$.  Moreover, for each $\lambda \in (0,2)$ there are finitely many $p$ and $q$ that produce examples. 

\end{proof}

\noindent \textbf{AI Declaration:} During the preparation of this manuscript, the authors used AI to assist with preliminary computations, sanity-checking proof steps, and to improve readability. All mathematical arguments, computations, and statements in the final paper were independently verified by the authors, who take full responsibility for the accuracy and integrity of the work.

\medskip

\noindent \textbf{Funding:} The first author was partially supported by the National Science Foundation, under grant number DMS-2342135.
\printbibliography
\bigskip
\noindent
\begin{minipage}{\textwidth}
\small
\textsc{Eric Cochran}, Department of Mathematics, University of California, Irvine, Irvine, CA, USA\\
\textit{Email address:} \texttt{ecochra2@uci.edu} 

\medskip
\textsc{Nazia Valiyakath}, Department of Mathematics, University of Rochester, Rochester, NY, USA\\
\textit{Email address:} \texttt{nvaliyak@ur.rochester.edu}

\medskip
\textsc{William Wylie}, Department of Mathematics, Syracuse University, Syracuse, NY, USA\\
\textit{Email address:} \texttt{wwylie@syr.edu}
\end{minipage}
\end{document}